\documentclass[12pt,reqno]{amsart}
\usepackage[T1]{fontenc}
\usepackage{lmodern,amssymb,mathtools,microtype}
\usepackage[letterpaper,textwidth=6.35in,textheight=8.65in,centering]{geometry}
\usepackage[hidelinks]{hyperref}
\hypersetup{pdftitle={Distinct sums and arithmetic means of powers},
 pdfauthor={Andre Hisatsuga, Rafael Miyazaki, Cosmin Pohoata, and Channing Yang}}
\newtheorem{theorem}{Theorem}[section]
\newtheorem{remark}{Remark}[section]
\newtheorem{corollary}[theorem]{Corollary}
\newtheorem{lemma}[theorem]{Lemma}
\newtheorem{proposition}[theorem]{Proposition}
\newtheorem{conjecture}[theorem]{Conjecture}
\numberwithin{equation}{section}
\newcommand{\E}{\mathbb E}
\newcommand{\PP}{\mathbb P}
\newcommand{\1}{\mathbf 1}
\newcommand{\N}{\mathbb N}
\newcommand{\Z}{\mathbb Z}
\newcommand{\ee}{\mathrm e}
\title[Distinct sums and arithmetic means of powers]{Distinct sums and arithmetic means of powers}
\author{Andr\'e Hisatsuga}
\author{Rafael Miyazaki}
\author{Cosmin Pohoata}
\author{Channing Yang}
\date{}
\begin{document}
\begin{abstract}
How large can a set $A\subseteq\{1^k,2^k,\ldots,n^k\}$ be if every $k$-term sum, with repetitions allowed, determines its summands up to permutation? For every fixed $k\ge2$ we prove that any such $B_k$-set satisfies $|A|\le n/(\log n)^{1-o_k(1)}$. Even the bound $|A|=o(n)$ was previously known only for squares, by Alon and Erd\H{o}s, and for cubes and fourth powers, by Croot, Mao, Pohoata, Sheffer, and Yip.

In contrast, we conjecture that such a $o(n)$ result is no longer possible if we only require uniqueness for the sums $ky$ with $y\in A$, or equivalently, if $x_1+\cdots+x_k=ky$ has only diagonal solutions in $A$. We prove this for squares, answering a question of Gyarmati and Ruzsa. In fact, for every $\varepsilon>0$ we can partition a subset of $\N$ of natural density at least $1-\varepsilon$ into finitely many classes of positive density so that squaring each class gives a set with no non-trivial three-term arithmetic progression.

Finally, fix the number $\ell\ge2$ of summands and let the exponent grow. For every $\varepsilon>0$, we find a single set $S\subseteq\N$ of natural density at least $1-\varepsilon$ such that $\{a^k:a\in S\}$ is a $B_\ell$-set for every sufficiently large $k$. The proof combines the original idea of Gyarmati and Ruzsa, which also lies behind our three-term progression free construction above, together with a rather surprising application of the Pila-Wilkie o-minimal point counting theorem. Using a separate argument conditional on Vojta's truncated height inequality, we also argue that one can even take $S=\N$.
\end{abstract}
\maketitle

\section{Introduction}
Write $[n]=\{1,\ldots,n\}$ and $P_k(n)=\{1^k,2^k,\ldots,n^k\}$. We consider two restrictions on the additive structure of a subset $A\subseteq P_k(n)$. The first requires that every equality
\begin{equation}\label{eq:distinct}
 x_1+\cdots+x_k=y_1+\cdots+y_k,\qquad x_i,y_i\in A,
\end{equation}
have the same multiset of summands on both sides. Such a set is called a $B_k$-set. Repetitions within a sum are allowed. The second requires the same conclusion only when $y_1=\cdots=y_k$.

\subsection{Distinct sums}
A $B_k$-set $A$ determines $\binom{|A|+k-1}{k}$ distinct $k$-term sums. For $A\subseteq P_k(n)$ they all lie in $[kn^k]$, giving $|A|\ll_k n$. Our first theorem saves a factor tending to infinity for every $k \geq 2$.

\begin{theorem}\label{thm:B_k-sets-of-kth-powers}
Let $k\ge2$ be fixed and let $A\subseteq P_k(n)$ be a $B_k$-set. For all sufficiently large $n$,
\[
 |A|\le \frac{n}{\log n}\exp\!\left(C_k\sqrt{\log\log n}\right)
\]
for a constant $C_k$ depending only on $k$. In particular, $|A|\le n/(\log n)^{1-o(1)}$ as $n\to\infty$.
\end{theorem}

For $k=2$ this is the problem of Sidon subsets of the squares. A Sidon set $A\subseteq P_2(n)$ gives $\binom{|A|+1}{2}$ distinct sums of two squares, all at most $2n^2$. By the Landau--Ramanujan theorem~\cite{Landau}, only $O(n^2/\sqrt{\log n})$ integers in this range are sums of two squares. As Alon and Erd\H os~\cite{AE} observed, this gives $|A|\ll n/(\log n)^{1/4}$.

In a recent paper~\cite{CMPSY}, Croot, Mao, Pohoata, Sheffer, and Yip improved upon this estimate for $k=2$ and established the first nontrivial result for $k=3$ and $k=4$. Specifically, they proved the bounds
\[
 n\exp\!\left(-c\frac{\log n}{\log\log n}\right),\qquad
 n\exp\!\left(-c\frac{\sqrt{\log n}}{\log\log n}\right),\qquad
 \frac{n}{(\log\log n)^{c'}}
\]
up to constant factors, for $k=2,3,4$, respectively. These estimates are stronger than Theorem~\ref{thm:B_k-sets-of-kth-powers} in degrees two and three. For fourth powers, Theorem~\ref{thm:B_k-sets-of-kth-powers} improves the saving from a power of $\log\log n$ to $(\log n)^{1-o(1)}$.

\begin{remark}\label{rem:sidon}
For Sidon sets $A\subseteq P_2(n)$, the bound in~\cite{CMPSY} can now be strengthened to the power saving $|A|\ll n^{1-c}$ for some absolute constant $c>0$ using GPT-6.3 Astra. A human-readable account will appear separately in due course.
\end{remark}

\noindent\textbf{Higher powers.}
Why is it difficult to extend the Alon--Erd\H{o}s argument beyond
squares? Recall that if $A\subseteq P_k(n)$ is a $B_k$-set, then
distinct multisets of $k$ elements of $A$ give distinct sums, so
\[
 \frac{|A|^k}{k!}\le \binom{|A|+k-1}{k}
 \le \big|\{x_1+\cdots+x_k:x_1,\ldots,x_k\in P_k(n)\}\big|.
\]
For $k=2$, the right-hand side is $o(n^2)$, since the integers
representable as sums of two squares have density zero. This
immediately gives $|A|=o(n)$. To obtain the same conclusion for
higher powers by this argument, we would need the right-hand side
to be $o(n^k)$.

For every fixed $k\ge3$, however, it is a classical conjecture
that a positive proportion of the integers are sums of $k$
positive $k$th powers. See Maynard's survey~\cite{Maynard} for
a beautiful account of this problem in the case of cubes, as
well as Hooley's conjecture~\cite{Hooley} and the probabilistic
model of Deshouillers, Hennecart, and Landreau~\cite{DHL}.
If this conjecture holds, then already among the integers up
to $n^k$ there are $\gg_k n^k$ distinct sums of $k$ elements
of $P_k(n)$, since every summand in such a representation is
necessarily at most $n^k$. Thus, for $k\ge3$, counting the
available sums alone is expected to give at best the trivial
bound $|A|\ll_k n$.

Our starting point is the argument of the first three authors~\cite{HMP} for $k=3,4$. Let $A\subseteq P_k(n)$ be a $B_k$-set with $|A|\ge\delta n$. For squarefree $Q\le n$, let $r(t)$ be the probability that two independent uniform elements of $A$ have difference $t\bmod Q$. The modular energy $|A|^4\sum_t r(t)^2$ counts quadruples with $Q\mid a+b-c-e$. Apart from $O(|A|^3)$ quadruples in which the pairs share an entry, fixing $a+b-c-e$ determines both pairs up to order by the $B_4$ property when $k=4$. For $k=3$ we also fix $a$ and cancel it when comparing two representations. Since there are $O(n^k/Q)$ possible multiples of $Q$,
\[
 Q\sum_t r(t)^2\ll \frac{Q}{|A|}+\frac{n^k}{|A|^k}\ll\delta^{-k}.
\]

The key idea in~\cite[Proposition~2.1]{HMP} is to weight differences according to which primes divide them. For each $p\mid Q$, let $A_p$ be the image of $A$ modulo $p$. Put mass $1/|A_p|$ at zero and spread the rest uniformly over the nonzero classes. Let $w$ be the product of these distributions modulo $Q$. Since $A$ occupies at most $\prod_{p\mid d}|A_p|$ classes modulo $d$, Cauchy--Schwarz and the Chinese remainder theorem give
\[
 \sum_{t:\,d\mid t}r(t)\ge\prod_{p\mid d}\frac1{|A_p|}=\sum_{t:\,d\mid t}w(t)
 \qquad(d\mid Q).
\]
Each local weight is largest at zero, so $w(t)$ is a nonnegative linear combination of the indicators $\1_{d\mid t}$. Thus $\sum_t r(t)w(t)\ge\sum_t w(t)^2$, and Cauchy--Schwarz gives
\[
 Q\sum_t r(t)^2\ge Q\sum_t w(t)^2
 =\prod_{p\mid Q}\left(1+\frac{(p/|A_p|-1)^2}{p-1}\right).
\]
Take $Q$ to be a product of primes $p\equiv1\pmod k$. Each contributes at least $1+1/p$ since $|A_p|\le1+(p-1)/k\le p/2$. Since the sum of their reciprocals diverges, for any fixed $\delta>0$ we can choose $Q$ to contradict the upper bound once $n\ge Q$.

The argument breaks down as soon as $k\ge5$. To exploit the
$B_k$ property in the upper bound, we now need to count pairs
of congruent $s$-term sums, where $s=\lceil k/2\rceil\ge3$.
The difficulty is that the corresponding lower bound
in~\cite[\S4]{HMP} becomes too weak. Indeed, the assumption
$|A_p|\le\alpha p$ for some fixed $\alpha<1$ now guarantees
only a factor of
\[
 1+\frac{(\alpha^{-1}-1)^s}{(p-1)^{s-1}}
\]
for each such prime $p$. As soon as $s\ge3$, the product of
these factors remains bounded, since $\sum_p p^{1-s}<\infty$.
We therefore lose precisely the divergence that made the
argument work for cubes and fourth powers.

To overcome this difficulty, we exploit instead the distribution of
$k$th powers modulo \emph{prime powers}. Indeed, a proportion
$1/p$ of the roots give rise to $k$th powers lying in the
single residue class $0\pmod{p^k}$. To see how this helps,
recall that by orthogonality the normalized modular energy
can be written as
\[
 \sum_{j\bmod Q}|F(j/Q)|^{2s},\qquad
 F(t)=\frac1{|A|}\sum_{x\in A}e^{2\pi i tx}.
\]
Whenever $p^k\mid Q$, the average of $F(a/p^k)$ over the
reduced residue classes modulo $p^k$ is precisely the
proportion of elements of $A$ whose roots are divisible by
$p$. If this proportion is $\gg 1/p$, convexity gives a
contribution of $\gg_k p^{k-2s}$ to the modular energy.
Since $2s\in\{k,k+1\}$, these contributions once again
have divergent sum over the primes.

In Section~\ref{sec:energy}, we show that this observation
already yields an elementary proof of $|A|=o(n)$ in every
degree (Theorem~\ref{prop:elementary}). To obtain the sharper
bound in Theorem~\ref{thm:B_k-sets-of-kth-powers}, we also
sample the modulus to accommodate larger primes and, in odd
degree, use the additive large sieve to handle the extra
summand in $2s=k+1$. We develop these ideas in
Section~\ref{sec:sampling}.

\subsection{Arithmetic means}
If all the terms on the right of~\eqref{eq:distinct} are equal, the equation becomes
\begin{equation}\label{eq:mean}
 x_1+\cdots+x_k=ky.
\end{equation}
In $[n]$, Roth's theorem~\cite{Roth} implies that every positive-density set contains a nondiagonal solution for large $n$. Indeed, a three-term progression supplies two endpoints, and we may fill the other $k-2$ places on the left with copies of its middle term. For the $k$th powers we conjecture a different answer.

\begin{conjecture}\label{conj:mean}
For every $k\ge2$ there exists $a_k>0$ such that, for every $n$, there is a set $A\subseteq P_k(n)$ with $|A|\ge a_kn$ in which every solution to~\eqref{eq:mean} satisfies $x_1=\cdots=x_k=y$.
\end{conjecture}

The case $k=2$ when Conjecture \ref{conj:mean} asks a linear size set in $\left\{1^2,2^2,\ldots,n^2\right\}$ without nontrivial three term arithmetic progressions is already quite interesting and has a lot of history. 

Briefly, the story begins, in some sense, with a theorem of Koml\'os, Sulyok, and Szemer\'edi~\cite{KSS} which shows that every set of $n$ integers contains a progression-free subset at least as large as the largest progression-free subset of $[n]$, up to a multiplicative constant. Thus Behrend's construction~\cite{Behrend} already gives $\gg n\exp(-C\sqrt{\log n})$ elements of $P_2(n)$. In \cite{OB}, O'Bryant improved upon this lower bound by leveraging the fact that the first $n$ squares contain only $O(n\log n)$ nonconstant three-term progressions. Adapting Behrend's construction to sets with so few progressions, he then obtained a progression-free subset of size $\gg n\exp(-C\sqrt{\log\log n})$. In a remarkable paper, this lower bound was later improved to $\gg n/\sqrt{\log\log n}$ by Gyarmati and Ruzsa~\cite{GR}, using an entirely new approach (which we will review below). 

In the same paper, Gyarmati and Ruzsa also asked whether or not the maximum is nevertheless $o(n)$. This very natural problem is later also discussed, for example, in the survey by Frantzikinakis~\cite[\S1]{F} as well as the recent work of Chapman, Chow, and Holdridge stated as Problem~C in~\cite{CCH}. 

Our second result answers this question in the negative. In fact, we prove the following covering statement. Here $d(S)=\lim_{n\to\infty}|S\cap[n]|/n$ denotes natural density whenever the limit exists.

\begin{theorem}\label{thm:3-ap-squares-almost-not-partition-regular}
For every $\varepsilon>0$ there are finitely many pairwise disjoint sets $S_1,\ldots,S_r\subseteq\N$, each having natural density, such that
\[
 \sum_{i=1}^r d(S_i)\ge 1-\varepsilon.
\]
For each $i$, every solution of $x^2+y^2=2z^2$ in $S_i$ satisfies $x=y=z$.
\end{theorem}

\begin{corollary}\label{cor:3-ap-squares-not-density-regular}
There is a set $S\subseteq\N$ of positive natural density whose squares contain no nonconstant three-term arithmetic progression. In particular the maximum size of a progression-free subset of $P_2(n)$ is $\gg n$.
\end{corollary}
\begin{proof}
Take $\varepsilon=1/2$. Since the $r$ class densities sum to at least $1/2$, some class $S$ has $d(S)\ge1/(2r)>0$. Its squares contain no nonconstant three-term progression, as the roots of such a progression would solve $x^2+y^2=2z^2$ in $S$. Squaring is injective on $[n]$, so the squares coming from $S\cap[n]$ form a subset of $P_2(n)$ of size $(d(S)+o(1))n$. This gives the claimed linear bound for large $n$. A singleton handles the finitely many smaller $n$ after decreasing the constant.
\end{proof}

In \cite{GR}, Gyarmati and Ruzsa also conjectured that every finite coloring of all of $\N$ admits a monochromatic nonconstant solution. The uncovered set in Theorem~\ref{thm:3-ap-squares-almost-not-partition-regular} leaves this partition question open. 

For $1<\gamma<2$, every subset of $\{\lfloor j^\gamma\rfloor:j\in\N\}$ of positive relative upper density contains a nonconstant three-term progression, by Saito and Yoshida~\cite[Corollary~5]{SY} (see also~\cite[Theorem~1.10]{CCH}). Corollary~\ref{cor:3-ap-squares-not-density-regular} shows that this conclusion fails at $\gamma=2$.

\bigskip

\noindent\textbf{The construction for squares.}
In~\cite{GR}, Gyarmati and Ruzsa select roots on which a signed count of prime factors is constant. Let $\nu_j(m)$ count the prime factors of $m$ congruent to $j\pmod8$, with multiplicity, and put $\rho(m)=\nu_5(m)-\nu_7(m)$. Given a solution of $x^2+y^2=2z^2$, divide the roots by their greatest common divisor and write $(x,y,z)=g(a,b,c)$. In this primitive triple, the prime factors of either endpoint $a,b$ are $1$ or $7\pmod8$, and those of the middle root $c$ are $1$ or $5\pmod8$. The common factor $g$ cancels in the differences, giving
\[
 \rho(z)-\rho(x)=\nu_5(c)+\nu_7(a),\qquad
 \rho(z)-\rho(y)=\nu_5(c)+\nu_7(b).
\]
If all three roots have the same value of $\rho$, every term on the right vanishes. Thus every prime factor of $abc$ must be $1\pmod8$.

Gyarmati and Ruzsa sieve the Pythagorean parameters of these remaining nonconstant primitive triples. Writing $c=u^2+v^2$, they subsequently bound the number of pairs $(u,v)\in[N]^2$ generating such triples by $O(N^2/(\log N)^{3/2})$~\cite[p.~111]{GR}. Every such $c\le X$ comes from a pair with $u,v\le\lfloor\sqrt X\rfloor$. Taking $N=\lfloor\sqrt X\rfloor$ therefore gives $O(X/(\log X)^{3/2})$ distinct middle roots up to $X$. Their reciprocals have finite sum, and removing all their multiples leaves a set of positive density, at least $\prod_c(1-1/c)>0$ by the Heilbronn--Rohrbach inequality~\cite[Lemmas~6--7, p.~113]{GR}. Within this set, each level of $\rho$ gives progression-free squares, since the middle root of any such progression would be a multiple $z=gc$ that was removed. The Tur\'an--Kubilius inequality puts $\gg n$ of the remaining roots in $[n]$ into an interval of $O(\sqrt{\log\log n})$ consecutive values of $\rho$. Choosing the most frequent value gives their bound of $\gg n/\sqrt{\log\log n}$ roots.

To obtain positive density, we give each occurrence of $p$ in the signed count the weight $(\log\log p)^{-3/4}$, which decays as $p$ grows. The resulting function $H$ has a limiting distribution, so finitely many unit intervals $[j,j+1)$ capture a proportion of the roots arbitrarily close to one. If $H(x),H(y),H(z)$ lie in the same unit interval, the two differences above, now weighted, are each less than one. The primitive triple may therefore have prime factors $5$ or $7\pmod8$, but their total weight is bounded by two. Each such prime is at most $\sqrt{2}\,c$, so its weight is at least $(\log\log(5c))^{-3/4}$. Thus at most $2(\log\log(5c))^{3/4}$ such factors occur in $abc$, counted with multiplicity.\footnote{Any fixed exponent $\alpha\in(1/2,1)$ works in place of $3/4$, since $2\alpha>1$ gives the convergence of $\sum_{p\ge5}1/(p(\log\log p)^{2\alpha})$ needed for the limiting distribution, while $\alpha<1$ keeps the number of allowed prime factors $o(\log\log c)$ in the sieve below.} Write $\mathcal C$ for the set of middle roots $c$ of nonconstant primitive triples satisfying this bound. Proposition~\ref{sq:exceptional} below shows that even with this allowance the possible middle roots have convergent reciprocal sum.

To construct one set of positive density, we can now follow Gyarmati and Ruzsa and remove every multiple of every $c\in\mathcal C$. The remaining set of roots $B$ has density $\delta\ge\prod_{c\in\mathcal C}(1-1/c)>0$ by the same Heilbronn--Rohrbach bound, since every $c\in\mathcal C$ exceeds one. Choose finitely many disjoint unit intervals so that the set of roots whose $H$-values lie outside their union has density less than $\delta/2$. For each chosen interval $I$, put $S_I=\{m\in B:H(m)\in I\}$. Each $S_I$ has natural density. Indeed, on multiples $m=r\ell$ we have $H(m)=H(r)+H(\ell)$, so the atomless limit law gives the density of the interval condition there. Inclusion--exclusion handles the finitely many exclusions $c\le U$, and the remaining exclusions cost at most $\sum_{c\in\mathcal C,\,c>U}1/c$ in every $[n]$. The densities of the $S_I$ therefore sum to at least $\delta/2$, so one fixed $S_I$ has positive density. If its squares contained a nonconstant progression, the common interval would force the primitive middle root $c$ into $\mathcal C$. Its multiple $z=gc$ would then have been removed from $B$. This gives $(d(S_I)+o(1))n\gg n$ progression-free squares among the first $n$ squares, as in Corollary~\ref{cor:3-ap-squares-not-density-regular}.

For the almost cover in Theorem~\ref{thm:3-ap-squares-almost-not-partition-regular}, removing the multiples of a single small $c$ would already cost density $1/c$. We therefore discard multiples only for $c\in\mathcal C$ above a threshold $T$, chosen so that $\sum_{c\in\mathcal C,\,c>T}1/c<\varepsilon/3$. For each of the finitely many $c\in\mathcal C$ with $c\le T$, choose a prime $p_c\mid c$. Primitivity forces $p_c\nmid a$, since a prime dividing both $a$ and $c$ would also divide $b$. Thus $v_{p_c}(z)>v_{p_c}(x)$. Recording this valuation in the color separates the two roots.

Let $P$ be the set of chosen primes. Choose $K$ with $\sum_{p\in P}p^{-K}<\varepsilon/3$ and discard the multiples of $p^K$ for $p\in P$. Finally, choose finitely many disjoint unit intervals so that the roots whose $H$-values lie outside their union have density less than $\varepsilon/3$. Color each retained root $m$ by the interval containing $H(m)$ and the vector $(v_p(m))_{p\in P}$. There are finitely many colors, since every recorded valuation is less than $K$. In a nonconstant solution of one color, the common interval forces $c\in\mathcal C$. If $c>T$, its multiple $z=gc$ was discarded. If $c\le T$, the recorded $p_c$-valuations of $x$ and $z$ differ. Thus every class gives progression-free squares. Each class has natural density by the same truncation argument as for $S_I$, since specifying the valuations adds only finitely many divisibility conditions. The three exclusions together cost at most $\varepsilon$ in upper density, so the densities of these disjoint classes sum to at least $1-\varepsilon$.

\bigskip

\noindent \textbf{Higher powers.} For every fixed $k\ge2$, a standard adaptation of Behrend's construction~\cite{Behrend} gives in general a subset of $[n]$ of size at least
\begin{equation} \label{behrend}
 n\exp\!\left(-(2\sqrt{2\log k}+o(1))\sqrt{\log n}\right)
\end{equation}
in which every solution to~\eqref{eq:mean} is diagonal. Like before, the theorem of Koml\'os, Sulyok, and Szemer\'edi~\cite{KSS} (see also~\cite[Theorem~4.4]{RuzsaII}) transfers this lower bound, up to a factor depending only on $k$, to any set of $n$ integers, in particular to $P_k(n)$.

In Section~\ref{sec:all-degrees} we include a simple construction that yields a modest improvement to \eqref{behrend} for all $k \geq 3$. Nevertheless, Conjecture \ref{conj:mean} remains open for every fixed $k \geq 3$.

\subsection{The exponent and the number of summands}\label{sec:two-parameters}
So far $k$ has played two roles, as the exponent and as the number of summands. What happens if we separate them? Given $k,\ell\ge2$, how much of $P_k(n)$ can we keep if we want every $\ell$-term sum to determine its summands up to permutation? How much can we keep if we ask this only of the sums $y+\cdots+y$? In the first case we seek a $B_\ell$-set $A\subseteq P_k(n)$. In the second we require only that
\begin{equation}\label{eq:general-mean}
 x_1+\cdots+x_\ell=\ell y,\qquad x_1,\ldots,x_\ell,y\in A,
\end{equation}
have no solutions other than $x_1=\cdots=x_\ell=y$.

\bigskip

\noindent\textbf{Fixing the exponent.}
As soon as $\ell>k$, counting the available sums gives a power saving for $B_\ell$-sets. Indeed,
\[
 \binom{|A|+\ell-1}{\ell}\le\ell n^k,\qquad\text{so}\qquad |A|\ll_\ell n^{k/\ell}.
\]
For each fixed $k\ge2$ and all sufficiently large $\ell$, even the weaker requirement that~\eqref{eq:general-mean} have only diagonal solutions forces $|A|=o(n)$. This follows by applying Chapman and Chow~\cite[Theorem~1.4]{CC} to the roots of $A$ with $P(t)=t^k$ and coefficients $1,\ldots,1,-\ell$.

For squares, Browning and Prendiville~\cite[Theorem~1.1]{BP}, building on work of Smith~\cite{Smith}, Keil~\cite{Keil}, and Henriot~\cite{Henriot}, give this conclusion for $\ell\ge4$. Corollary~\ref{cor:3-ap-squares-not-density-regular} lets us keep a positive proportion for $\ell=2$. 

\bigskip

\noindent\textbf{Fixing the number of summands.}
For the mean equation with $\ell=2$ we can keep \emph{all} the $k$th powers as soon as $k\ge3$. Indeed, Darmon and Merel~\cite[Main Theorem, part~1]{DM} proved that the only positive integer solutions of $a^k+b^k=2c^k$ are $a=b=c$. The cubes nevertheless fail to form a Sidon set, since
\[
 1^3+12^3=9^3+10^3.
\]

For general $\ell$, Salberger and Wooley~\cite[Corollary~1.4]{SW} showed that if $k$ is sufficiently large in terms of $\ell$, then all but $o(n^\ell)$ of the multisets of $\ell$ elements of $P_k(n)$ are determined by their sum. Can we make \emph{every} sum unique by removing a small proportion of the powers? Our third result shows that we can even choose a single set of roots that works for every sufficiently large exponent.

\begin{theorem}\label{thm:high-powers}
Fix $\ell\ge2$ and $0<\varepsilon<1$. For every sufficiently large integer $K$ there is a set $S_K\subseteq\N$ having natural density such that
\[
 |S_K\cap[n]|\ge (1-C_{\ell,\varepsilon}K^{-1+\varepsilon})n
 \qquad\text{for every }n\ge1.
\]
For every integer $k\ge K$, the set $\{a^k:a\in S_K\}$ is a $B_\ell$-set.
\end{theorem}

In particular, the same roots work in~\eqref{eq:general-mean} for every $k\ge K$. 

The proof in Section~\ref{sec:high-powers} brings us back to the construction for squares. There we removed multiples of certain primitive middle roots. Here, starting from two different representations of a sum, we cancel common terms, take a minimal nonempty vanishing subsum of their difference and divide its roots by their greatest common divisor. We then remove all multiples of the largest root $M$ of this primitive relation. In order to ensure that the resulting set is dense, the key is to control these primitive relations for \emph{all} $k\ge K$ together. A beautiful observation, due to Chat GPT, is that one can indeed do this by encoding the exponent itself as a coordinate and then applying the Pila--Wilkie theorem o-minimal point counting \cite{PW}. This will show that only $O_{\ell,\varepsilon}(B^\varepsilon)$ such relations have $M\le B$, which will be just enough to apply the same Heilbronn-Rohrbach inequality, as before.

Another natural question inspired by \cite{EG} is if we can take $S_K=\N$ in Theorem~\ref{thm:high-powers}. In \cite{EG}, Erd\H{o}s and Graham suggested themselves that $\left\{1^5,2^5,\ldots,n^5\right\}$ could be a Sidon set. In this direction, we can show that Vojta's truncated height inequality~\cite[Conjecture~2.3]{VojtaABC} rules out these primitive relations altogether for sufficiently large $k$. 

\begin{theorem}\label{thm:all-powers}
Assume Vojta's truncated height inequality. For every fixed $\ell\ge2$ there exists $k_0=k_0(\ell)$ such that $P_k(n)$ is a $B_\ell$-set for every $k\ge k_0$ and every $n\ge1$.
\end{theorem}

Unfortunately, our argument cannot ensure that for $\ell=2$ one can take $k_0=5$. On a more positive note, OpenAI~\cite[Theorem~A]{OpenAI} has recently announced a proof of Vojta's truncated height inequality, so Theorem \ref{thm:all-powers} might in fact be an unconditional result. 

\bigskip

\noindent\textbf{Notation.}
We write $\N=\{1,2,\ldots\}$ for the set of positive integers. The letter $p$ always denotes a prime, and all logarithms are natural. We write $\pi(x)$ for the number of primes at most $x$ and $v_p(m)$ for the exponent of $p$ in the prime factorization of $m\in\N$. The condition $(a,q)=1$ means that $a$ and $q$ are coprime.

We use $\PP$ and $\E$ to denote probability and expectation, respectively, and $\1_E$ for the indicator of a set or event $E$. In $\PP_{x\in X}$ and $\E_{x\in X}$, the element $x$ is chosen uniformly from the finite set $X$.

For $f,g\ge0$, we use Vinogradov's notation $f\ll g$ (equivalently, $g\gg f$ or $f=O(g)$) to mean that $f\le Cg$ for some constant $C>0$. We write $f\asymp g$ if both $f\ll g$ and $g\ll f$. A subscript, as in $f\ll_k g$, indicates that the implied constant may depend on $k$. We write $f=o(g)$ if $f/g\to0$ in the limit under consideration. In particular, $o_k(1)$ denotes a quantity tending to zero as $n\to\infty$ for each fixed $k$.

\section{Modular energy and divisibility of the roots}\label{sec:energy}

Fix $k\ge2$, put $s=\lceil k/2\rceil$, and write $e(t)=\exp(2\pi i t)$. For a nonempty finite set of integers $A$ and a positive integer $Q$, put
\[
 F(t)=\frac1{|A|}\sum_{a\in A}e(at),\qquad
 \mathcal E_s(A;Q)=\sum_{j\bmod Q}|F(j/Q)|^{2s}.
\]
Expanding $|F(j/Q)|^{2s}$ gives one term for every pair of ordered $s$-tuples in $A$. If $D$ is the difference of their sums, then $\sum_{j\bmod Q}e(jD/Q)=Q\1_{Q\mid D}$. Hence $\mathcal E_s(A;Q)$ is $Q/|A|^{2s}$ times the number of pairs with congruent sums modulo $Q$. The zero frequency contributes one. The following upper bound extends the difference count in~\cite[Lemma~3.1]{HMP}.

\begin{lemma}\label{lem:energy-upper-bounds}
If $A\subseteq[N]$ is a nonempty $B_k$-set and $Q\ge1$, then
\[
 \mathcal E_s(A;Q)\ll_k \frac{Q}{|A|}+\frac{N}{|A|^k}.
\]
\end{lemma}

\begin{proof}
If two tuples have an entry in common, we can choose its two positions in $s^2$ ways and then assign values freely to the $2s-1$ positions left after identifying those two. This bounds the number of such pairs by $s^2|A|^{2s-1}$. For a pair with disjoint supports and congruent sums, its signed difference $D$ is a multiple of $Q$ in $[-sN,sN]$. If $D=0$, padding the two sums with the same $k-s$ entries and applying the $B_k$ property would identify their multisets, contradicting disjointness. Thus there are at most $2\lfloor sN/Q\rfloor$ choices for $D$.

Fix $D$. In even degree the two tuples together have $2s=k$ entries. In odd degree they have $2s=k+1$ entries, so we also fix the first entry of the positive tuple and remove it. In either case the remaining positive and negative multisets $U,V$ have total size $k$ and a prescribed difference $\sum U-\sum V$. If $U',V'$ is a second completion, then
\[
 \sum U+\sum V'=\sum U'+\sum V.
\]
Both sides now contain exactly $k$ summands, so the $B_k$ property gives $U\uplus V'=U'\uplus V$, where $\uplus$ denotes multiset union. Thus the signed multiplicity of each element is the same in the two completions. Since the positive and negative supports are disjoint, each signed multiplicity determines both multiplicities separately. This fixes $U,V$ and leaves at most $(s!)^2$ orderings. The extra entry fixed in odd degree accounts for the factor $|A|^{2s-k}$ below. In all there are
\[
 O_k\!\left(|A|^{2s-1}+\frac NQ|A|^{2s-k}\right)
\]
pairs. Multiplication by $Q/|A|^{2s}$ proves the claim.
\end{proof}

Throughout the arguments for $B_k$-sets write $A=\{b^k:b\in B\}$, with $\varnothing\ne B\subseteq[n]$, and let
\[
 \delta=|B|/n,\qquad
 \theta_d=\frac{|B\cap d\Z|}{|B|},\qquad
 \beta_d=d\delta\theta_d=\frac{d}{n}|B\cap d\Z|.
\]
If $A$ is a $B_k$-set, apply Lemma~\ref{lem:energy-upper-bounds} with $N=n^k$ and $|A|=\delta n$. For $Q\le n$ the first term is at most $\delta^{-1}$, while the second equals $\delta^{-k}$. Since $\delta\le1$, this gives
\begin{equation}\label{eq:budget}
 \mathcal E_s(A;Q)\ll_k\delta^{-k}\qquad (Q\le n).
\end{equation}
We now identify the frequencies that detect $d\mid b$. As usual, $\varphi$ is Euler's totient function.

\begin{lemma}\label{lem:primitive}
For any positive integer $M$,
\[
 \sum_{d\mid M}\varphi(d^k)\,\theta_d^{2s}
 \le \mathcal E_s(A;M^k).
\]
\end{lemma}

\begin{proof}
For a prime power $p^j$ with $j\ge1$, subtracting the sum over multiples of $p$ from the sum over all residues gives
\[
 \sum_{\substack{a\bmod p^j\\ p\nmid a}}e(am/p^j)
 =p^j\1_{p^j\mid m}-p^{j-1}\1_{p^{j-1}\mid m}.
\]
Take $j=k\ell$ and $m=b^k$. Since $v_p(b^k)=k v_p(b)$ and $k\ge2$, the condition $v_p(b^k)\ge k\ell-1$ already forces $v_p(b^k)\ge k\ell$. Both indicators therefore equal $\1_{p^\ell\mid b}$, and the right side becomes $\varphi(p^{k\ell})\1_{p^\ell\mid b}$.

The sum on the left factors over coprime moduli. Indeed, for coprime $u,v$ every unit $a\bmod uv$ has a unique expression $a=rv+tu\pmod{uv}$ with $r\bmod u$ and $t\bmod v$ both units. Then $e(am/(uv))=e(rm/u)e(tm/v)$, so summing over $a$ multiplies the two local sums. Applying this to the prime-power factors of $d^k$ and dividing by $\varphi(d^k)$ gives
\[
 \frac{1}{\varphi(d^k)}
 \sum_{\substack{a\bmod d^k\\(a,d)=1}}e(ab^k/d^k)=\1_{d\mid b}.
\]
Average this identity over $b\in B$. On the left we may sum over $b$ first to obtain the Fourier average
\[
 \frac{1}{\varphi(d^k)}\sum_{\substack{a\bmod d^k\\(a,d)=1}}F(a/d^k)
 =\frac{1}{|B|}\sum_{b\in B}\1_{d\mid b}=\theta_d.
\]
By convexity of $z\mapsto |z|^{2s}$,
\[
 \varphi(d^k)\theta_d^{2s}
 \le \sum_{\substack{a\bmod d^k\\(a,d)=1}} |F(a/d^k)|^{2s}.
\]
When $d\mid M$, each $a/d^k$ is a frequency $j/M^k$, with $j=a(M/d)^k$. Its reduced denominator is exactly $d^k$, so distinct divisors $d$ select disjoint frequencies. For $d=1$ the sum consists of the zero frequency alone. Summing the displayed inequality over $d\mid M$ gives the claim.
\end{proof}

\subsection{A weaker bound in all degrees}\label{sec:odd}

In this section, we use Lemma \ref{lem:energy-upper-bounds} and Lemma \ref{lem:primitive} to prove the following weaker version of Theorem \ref{thm:B_k-sets-of-kth-powers}.

\begin{theorem}\label{prop:elementary}
For fixed $k\ge2$ and all sufficiently large $n$, a $B_k$-set $A\subseteq P_k(n)$ satisfies
\[
 |A|\ll_k n(\log\log n)^{-c_k},\qquad c_k=\frac{1-k^{-1/k}}{2k+1}.
\]
\end{theorem}

Theorem \ref{prop:elementary} thus confirms that $B_k$ sets in $P_k(n)$ have indeed size $o(n)$ for every fixed $k \geq 2$.

\begin{proof}
We may assume $A$ is nonempty and $n$ is sufficiently large. Like before, let $B$ be the set of roots of $A$, that $\delta=|B|/n$, and that $\theta_d$ is the proportion of $B$ divisible by $d$. We give each root an extra factor $1+1/k$ in weight for every small prime dividing it. We will bound the average weight on $B$ from below using only its density, and from above using the restrictions that the $B_k$ property places on the $\theta_d$.

Choose $Y=c\log n$ and $M=\prod_{p\le Y}p$. By Chebyshev's estimate $\sum_{p\le Y}\log p\ll Y$, we can fix $c>0$ sufficiently small in terms of $k$ that $M^k\le n$. Set
\[
 H=\sum_{p\le Y}\frac1p,\qquad
 \omega_Y(b)=\#\{p\le Y:p\mid b\},\qquad
 w(b)=(1+1/k)^{\omega_Y(b)}.
\]
First consider $1/w(b)$. For a uniform residue modulo $M$, a prime $p\le Y$ divides the residue with probability $1/p$. Its contribution to $1/w(b)$ then equals $k/(k+1)$ and otherwise equals one. The mean of this local factor is therefore $1-1/((k+1)p)$. The Chinese remainder theorem makes these factors independent modulo $M$. Since $M\le n$, each residue class occurs at most $\lceil n/M\rceil\le 2n/M$ times in $[n]$. It follows that
\[
 \frac1n\sum_{b\le n}\frac1{w(b)}
 \le 2\prod_{p\le Y}\left(1-\frac1{(k+1)p}\right)
 \le 2\exp\!\left(-\frac H{k+1}\right).
\]
Restricting the sum to $B$ and dividing by $|B|=\delta n$ costs at most a factor $1/\delta$. By Cauchy--Schwarz, the mean of $w$ on $B$ times the mean of $1/w$ on $B$ is at least one. Thus
\begin{equation}\label{eq:odd-low}
 \frac1{|B|}\sum_{b\in B}w(b)\ge \frac{\delta}{2}\exp\!\left(\frac H{k+1}\right).
\end{equation}

For the upper bound, expand $w(b)=\prod_{p\le Y}(1+k^{-1}\1_{p\mid b})$. Each subset of the primes gives a divisor $d$ of $M$, and its term has average $k^{-\omega_Y(d)}\theta_d$ on $B$. The energy estimate controls the $(k+1)$st powers of these divisibility proportions. Indeed, $2s\le k+1$ and $0\le\theta_d\le1$, so Lemma~\ref{lem:primitive} and~\eqref{eq:budget} with $Q=M^k$ give
\[
 \sum_{d\mid M}\varphi(d^k)\theta_d^{k+1}
 \le \mathcal E_s(A;M^k)\ll_k\delta^{-k}.
\]
To use this bound, split each summand $k^{-\omega_Y(d)}\theta_d$ into the factors $\varphi(d^k)^{1/(k+1)}\theta_d$ and $k^{-\omega_Y(d)}\varphi(d^k)^{-1/(k+1)}$. H\"older's inequality with exponents $k+1$ and $(k+1)/k$ gives
\begin{align*}
 \left(\frac1{|B|}\sum_{b\in B}w(b)\right)^{k+1}
 &=\left(\sum_{d\mid M}k^{-\omega_Y(d)}\theta_d\right)^{k+1}\\
 &\ll_k \delta^{-k}
 \left(\prod_{p\le Y}\left(1+\frac{k^{-1-1/k}}{\varphi(p^k)^{1/k}}\right)\right)^k .
\end{align*}
The product comes from summing the second factor to the power $(k+1)/k$ over all squarefree divisors of $M$. Since
$\varphi(p^k)^{-1/k}=p^{-1}(1-1/p)^{-1/k}=p^{-1}+O_k(p^{-2})$,
using $\log(1+x)\le x$ bounds the logarithm of the product, including its outer power $k$, by
\[
 k\cdot k^{-1-1/k}\sum_{p\le Y}\bigl(p^{-1}+O_k(p^{-2})\bigr)
 =k^{-1/k}H+O_k(1).
\]
Raising~\eqref{eq:odd-low} to the power $k+1$ and comparing the two estimates gives
\[
 \delta^{k+1}\exp(H)\ll_k \delta^{-k}\exp(k^{-1/k}H),
 \qquad
 \delta^{2k+1}\ll_k\exp\bigl(-(1-k^{-1/k})H\bigr).
\]
Finally, Mertens' theorem gives $H=\log\log Y+O(1)$, so $\exp(H)\asymp\log Y\asymp\log\log n$. Taking the $(2k+1)$st root and multiplying by $n$ proves Theorem \ref{prop:elementary}.
\end{proof}

\bigskip

To prove Theorem \ref{thm:B_k-sets-of-kth-powers}, we will require a few additional ideas. The first one is an elementary sieve estimate based on the Chinese Remainder Theorem, which we will in fact also use later in the proof of Theorem \ref{thm:3-ap-squares-almost-not-partition-regular}. 

\subsection{An elementary sieve estimate}\label{sec:brun}
Suppose that each prime $p\le R$ specifies a set of residue classes. We say that a point \emph{hits} $p$ if its reduction modulo $p$ lies in that set. For example, in one dimension a hit can mean simply that $p\mid x$. If a point hits $h$ primes, giving it weight $5^{-h}$ lets us bound the proportion of points with few hits. We will also need weights that vary with $p$.

For a uniform point modulo $\prod_{p\le R}p$, the Chinese remainder theorem makes the hits independent. Our points lie in the finite box $[X]^m$, and the full product of primes can be much larger than $X$. The idea is to use independence only for intersections of about $\log\log X$ local conditions at a time.

\begin{lemma}\label{lem:brun}
Let $X$ tend to infinity through the positive integers, let $L=\log\log X$, and suppose $2\le R\le X$ satisfies $L\log R=o(\log X)$. Fix $m\in\{1,2\}$ and choose $\mathbf x$ uniformly from $[X]^m$. For each prime $p\le R$, choose a set $A_p\subseteq(\Z/p\Z)^m$ and put
\[
 g_p=\frac{|A_p|}{p^m},\qquad I_p=\1_{\{\mathbf x\bmod p\,\in A_p\}}.
\]
If $G=\sum_{p\le R}g_p\le 2L$, then for any weights $0\le t_p\le1$,
\[
 \E\prod_{p\le R}(1-t_p I_p)
 \le \prod_{p\le R}(1-t_p g_p)+O((\log X)^{-3}).
\]
\end{lemma}

\begin{proof}
For $u=(u_p)_{p\le R}$ with $0\le u_p\le1$, put $e_j(u)=\sum_{|S|=j}\prod_{p\in S}u_p$, where $S$ ranges over sets of primes at most $R$ and $e_0(u)=1$. For even $J$, the Bonferroni inequalities give
\[
 0\le \sum_{j=0}^{J}(-1)^j e_j(u)-\prod_{p\le R}(1-u_p)\le e_{J+1}(u).
\]
Indeed, for independent events with probabilities $u_p$, the product is the probability that none occurs. The inclusion--exclusion sums through degrees $J$ and $J+1$ bound this probability from above and below, respectively.

Take $J$ to be the least even integer at least $30L$. For each fixed $\mathbf x$, the values $t_pI_p(\mathbf x)$ are numbers in $[0,1]$, so the inequality above applies to them regardless of any dependence among the indicators. Applying the left-hand inequality with $u_p=t_pI_p$, expanding each $e_j$, and averaging over $\mathbf x$ gives
\[
 \E_{\mathbf x}\prod_{p\le R}(1-t_pI_p)
 \le \sum_{j=0}^{J}(-1)^j\sum_{|S|=j}
       \Bigl(\prod_{p\in S}t_p\Bigr)
       \PP_{\mathbf x}\bigl(\mathbf x\bmod p\in A_p\text{ for all }p\in S\bigr).
\]
The probability in each summand is $\E_{\mathbf x}\prod_{p\in S} I_p$, since the product is the indicator that all the congruence conditions in $S$ hold. To estimate this probability, put $d_S=\prod_{p\in S}p$. By the Chinese remainder theorem, the proportion of points hitting every condition in $S$ is exactly $\prod_{p\in S}g_p$ in each complete box of side $d_S$. Shortening each side of $[X]^m$ to $d_S\lfloor X/d_S\rfloor$ leaves a union of complete boxes and removes at most a proportion $md_S/X$ of the points. Thus
\[
 \left|\E\prod_{p\in S}I_p-\prod_{p\in S}g_p\right|\le \frac{md_S}{X}.
\]
Substituting this estimate in the averaged inequality and taking absolute values of the error terms gives
\[
 \E_{\mathbf x}\prod_{p\le R}(1-t_pI_p)
 \le \sum_{j=0}^{J}(-1)^j\sum_{|S|=j}\prod_{p\in S}(t_pg_p)
     +\frac{m}{X}\sum_{|S|\le J}d_S\prod_{p\in S}t_p.
\]
For $u_p=t_pg_p$, the inner sum in the main term is $e_j(u)$, so the main term is precisely the even Bonferroni truncation $\sum_{j=0}^{J}(-1)^j e_j(u)$. In the error term, $\prod_{p\in S}t_p\le1$, and distinct sets $S$ give distinct integers $d_S\le R^J$ by unique factorization. Hence
\[
 \frac{m}{X}\sum_{|S|\le J}d_S\prod_{p\in S}t_p
 \le \frac{m}{X}\sum_{d\le R^J}d
 \ll \frac{R^{2J}}{X}=X^{-1+o(1)},
\]
since $J=O(L)$ and $L\log R=o(\log X)$.

By the right-hand Bonferroni inequality above, the main term exceeds $\prod_{p\le R}(1-t_pg_p)$ by at most $e_{J+1}(u)$. Writing $r=J+1$, we have
\[
 e_r(u)\le\frac{(\sum_{p\le R}t_pg_p)^r}{r!}
 \le\left(\frac{\ee G}{r}\right)^r
 \le (\ee/15)^{30L}\ll (\log X)^{-3}.
\]
Here the expanded $r$th power counts each set of $r$ distinct primes $r!$ times. The remaining estimates follow from $r!\ge(r/\ee)^r$, $G\le2L$, and $r\ge30L$. Inserting the Bonferroni bound into the averaged inequality now gives
\begin{align*}
 \E_{\mathbf x}\prod_{p\le R}(1-t_pI_p)
 &\le \sum_{j=0}^{J}(-1)^j e_j(u)
       +O\!\left(\frac{R^{2J}}{X}\right)\\
 &\le \prod_{p\le R}(1-t_pg_p)+e_{J+1}(u)
       +O\!\left(\frac{R^{2J}}{X}\right)\\
 &\le \prod_{p\le R}(1-t_pg_p)+O\bigl((\log X)^{-3}\bigr).
\end{align*}
Indeed, the bound above gives $e_{J+1}(u)\ll(\log X)^{-3}$, and the CRT error is smaller since $R^{2J}/X=X^{-1+o(1)}=o((\log X)^{-3})$.
\end{proof}

\section{The logarithmic saving}\label{sec:sampling}

The proof of Theorem \ref{prop:elementary} used a modulus divisible by every $p^k$ with $p\le c\log n$. To use larger primes, we select a random subset whose product is still small. The main estimate controls the divisibility of the roots by products of the selected primes. We first prove this estimate, then deduce Theorem~\ref{thm:B_k-sets-of-kth-powers}.

\subsection{Sampling the modulus}
Let $A=\{b^k:b\in B\}$ be a nonempty $B_k$-set with $B\subseteq[n]$. Recall that $\beta_d=d|B\cap d\Z|/n$. Throughout this section $n$ is sufficiently large in terms of $k$. Set
\[
 D=\log n,\qquad L=\log D,\qquad z=\exp(L^3),\qquad Y=\exp(D/L^2).
\]
Let $\mathcal P$ be the primes in $(z,Y]$. By Mertens' theorem,
\begin{equation}\label{eq:prime-mass}
 H=\sum_{p\in\mathcal P}\frac1p
 =\log\log Y-\log\log z+O(1)=L-5\log L+O(1).
\end{equation}
Here $\log\log Y=L-2\log L$ and $\log\log z=3\log L$. Put $r=\lfloor 8L\rfloor$. Let $\mathcal D$ consist of squarefree products of at most $r$ primes in $\mathcal P$, including $1$, and put
\[
 \mathcal D_* =\{d\in\mathcal D:\beta_d\ge\exp(-L^3/2)\}.
\]
Choose each $p\in\mathcal P$ independently with probability
\[
 q_p=\frac{\kappa D}{L p\log p},\qquad \kappa=\frac{1}{100k}.
\]
Since $p>z$ and $D/z=\exp(L-L^3)=o(1)$, we have $0<q_p\le D/z<1$ for large $n$. Let $M$ be the product of the sampled primes. For $d\in\mathcal D$ the probability that $d\mid M$ is $q_d=\prod_{p\mid d}q_p$, with $q_1=1$. Call $M$ admissible if $M^k\le n^{1/4}$. Conditional on $d\mid M$, the primes dividing $d$ have all been selected, and each of the others is still selected with probability $q_p$. Hence, for every $d\in\mathcal D$,
\begin{equation}\label{eq:admissible}
 \E(\log M\mid d\mid M)
 =\log d+\sum_{\substack{p\in\mathcal P\\p\nmid d}}q_p\log p
 \le \frac{8D}{L}+\frac{\kappa DH}{L}.
\end{equation}
Here $\log d\le r\log Y\le 8D/L$ and $q_p\log p=\kappa D/(Lp)$. An inadmissible sample has $\log M>D/(4k)$. Markov's inequality bounds its conditional probability by $32k/L+4k\kappa H/L$. This upper bound tends to $1/25$, since $H/L\to1$, so for large $n$ we have
$\PP(M\text{ admissible}\mid d\mid M)\ge3/4$ uniformly in $d$.

\begin{proposition}\label{prop:sample}
Let $k\ge2$ be fixed and suppose $A=\{b^k:b\in B\}\subseteq P_k(n)$ is a $B_k$-set. With the sampling probabilities above,
\[
 \sum_{d\in\mathcal D_*} q_d\beta_d^k\ll_k 1.
\]
\end{proposition}

\begin{proof}[Proof in even degree]
Here $2s=k$. For an admissible $M$ we have $M^k\le n$, so Lemma~\ref{lem:primitive} and~\eqref{eq:budget}, multiplied by $\delta^k$, give
\[
 \sum_{d\mid M}\frac{\varphi(d)}{d}\beta_d^k\ll_k 1.
\]
Indeed, $\delta\theta_d=\beta_d/d$ and $\varphi(d^k)/d^k=\varphi(d)/d$. An admissible $M$ contains at most $D$ primes, since the product of $j$ primes is at least $2^j$ and $M\le n^{1/(4k)}$. All these primes exceed $z$. Hence for each $d\mid M$,
\[
 \frac{\varphi(d)}d=\prod_{p\mid d}(1-1/p)
 \ge 1-\sum_{p\mid d}1/p\ge 1-D/z\ge 1/2.
\]
Now restrict the sum to $d\in\mathcal D_*$ and give inadmissible samples weight zero. A given $d$ appears with probability $q_d\,\PP(M\text{ admissible}\mid d\mid M)\ge 3q_d/4$. Taking expectations therefore gives
\[
 1\gg_k
 \sum_{d\in\mathcal D_*}\beta_d^k\,\PP(\{d\mid M\}\cap\{M\text{ admissible}\})
 \ge \tfrac34\sum_{d\in\mathcal D_*}q_d\beta_d^k.
\]
\end{proof}

\subsection{The signed count in odd degree}
Suppose now that $k$ is odd. In the energy estimate we have $2s=k+1$, so after multiplication by $\delta^{k+1}$ the term for $d$ becomes
\[
 \varphi(d^k)(\delta\theta_d)^{k+1}
 =\frac{\varphi(d)}{d}\,\frac{\beta_d^{k+1}}d.
\]
The extra factor $\beta_d/d$ can be small. To obtain a bound for $\beta_d^k$, we instead count tuples with exactly $k$ entries, taking $s$ positive entries and $k-s$ negative entries. Write $\sigma_i=1$ for $i\le s$ and $\sigma_i=-1$ otherwise. For every integer $1\le Q\le n$,
\begin{equation}\label{eq:signed-upper}
 \#\left\{(b_1,\ldots,b_k)\in B^k:
    \sum_{i=1}^k\sigma_i b_i^k\equiv0\pmod Q\right\}\ll_k n^k/Q .
\end{equation}
To see this, first count tuples with a common root on opposite sides. Choosing its two positions costs $O_k(1)$ and leaves at most $k-1$ free entries, so there are $O_k(n^{k-1})$ such tuples. For the others, fix the integer difference $\sum_i\sigma_i b_i^k$. It is a multiple of $Q$ in $[-kn^k,kn^k]$, giving $O_k(n^k/Q)$ choices. For a fixed difference, exchanging the negative entries of two representations produces equal sums of $s+(k-s)=k$ powers on each side. The $B_k$ property identifies their multisets. As in Lemma~\ref{lem:energy-upper-bounds}, this fixes the signed multiplicity of every power, hence its side and multiplicity because the two sides are disjoint. Only the order of the entries remains, giving at most $s!(k-s)!$ tuples per difference. Since $Q\le n$, the term $n^{k-1}$ is also at most $n^k/Q$.

For an admissible $M$ and $d\mid M$, we shall count tuples in~\eqref{eq:signed-upper} for which every root is divisible by $d$ and each root is coprime to $M/d$. These conditions are disjoint for different $d\mid M$. We first count solutions among the unit residues modulo $(M/d)^k$. We then show that for many samples a positive proportion of these solutions lift to tuples of roots in $B$.

\begin{lemma}\label{lem:units}
Let $k\ge3$ be odd. For each positive integer $q$, define
\[
 \Gamma(q)=\left\{\mathbf x\in ((\Z/q\Z)^\times)^k:
               \sum_{i=1}^k\sigma_i x_i^k\equiv0\pmod q\right\}.
\]
Let $M$ be an admissible sampled modulus, let $d\mid M$, and put $V=(M/d)^k$. Then $|\Gamma(V)|\gg_k V^{k-1}$. For a uniformly chosen point of $\Gamma(V)$, each coordinate is uniformly distributed among the units modulo $V$.
\end{lemma}
\begin{proof}
The assertion for $V=1$ uses the unique residue modulo one. Otherwise let $p\mid V$, so $p>z>k$. Write $S_p(a)=\sum_{x\in\mathbb F_p^\times}e(ax^k/p)$. We claim that $|S_p(a)|\le k\sqrt p$ when $a\not\equiv0\pmod p$. Since $\mathbb F_p^\times$ is cyclic, character orthogonality gives
\[
 \#\{x\in\mathbb F_p^\times:x^k=t\}
 =\sum_{\chi^k=1}\chi(t)\qquad(t\in\mathbb F_p^\times).
\]
Both sides are $\gcd(k,p-1)$ on the subgroup of $k$th powers and zero off it. Grouping $S_p(a)$ by $t=x^k$ therefore writes it as a sum of at most $k$ Gauss sums. The principal character contributes $-1$. For a nonprincipal $\chi$, squaring the magnitude and writing $t=uv$ in the double sum gives
\[
 \left|\sum_{t\ne0}\chi(t)e(at/p)\right|^2
 =\sum_{u\ne0}\chi(u)\sum_{v\ne0}e(a(u-1)v/p)=p.
\]
Indeed, the inner sum is $p-1$ for $u=1$ and $-1$ otherwise, and $\sum_{u\ne0}\chi(u)=0$. This proves the claimed estimate for $S_p(a)$.

By additive orthogonality, the number of unit solutions modulo $p$ is
\[
 |\Gamma(p)|=\frac1p\sum_{a\bmod p}\prod_{i=1}^k S_p(\sigma_i a).
\]
The term $a=0$ contributes $(p-1)^k/p$, and the other $p-1$ terms contribute $O_k(p^{k/2})$ in total. Dividing by $p^{k-1}$ gives
\[
 \frac{|\Gamma(p)|}{p^{k-1}}=(1-1/p)^k+O_k(p^{1-k/2}).
\]

To count lifts, put $G(\mathbf x)=\sum_i\sigma_i x_i^k$. Given a unit solution $\mathbf x$ modulo $p^j$, choose integer representatives. A lift to $p^{j+1}$ has the form $\mathbf x+p^j\mathbf h$ with $\mathbf h\in\mathbb F_p^k$. Expanding and dividing by $p^j$ gives the single condition
\[
 G(\mathbf x)/p^j+\sum_{i=1}^k\sigma_i k x_i^{k-1}h_i\equiv0\pmod p.
\]
The coefficient of $h_k$ is a unit, so each of the $p^{k-1}$ choices of $h_1,\ldots,h_{k-1}$ gives exactly one $h_k$. Thus the number of solutions and the normalizing factor $(p^j)^{k-1}$ both increase by $p^{k-1}$ at each lift. Thus $|\Gamma(p^k)|/(p^k)^{k-1}=|\Gamma(p)|/p^{k-1}$. Since $M$ is squarefree, $V=\prod_{p\mid V}p^k$. The Chinese remainder theorem now gives
\[
 \frac{|\Gamma(V)|}{V^{k-1}}
 =\prod_{p\mid V}\frac{|\Gamma(p)|}{p^{k-1}}.
\]
As $k\ge3$, each factor is at least $1-C_k/\sqrt p$ for some $C_k$. There are at most $D$ factors. For large $n$, each $C_k/\sqrt p$ is less than one, so the product is at least $1-\sum_{p\mid V} C_k/\sqrt p\ge 1-C_kD/\sqrt z$. Since $D/\sqrt z=\exp(L-L^3/2)=o(1)$, this is at least $1/2$.

Finally fix a coordinate $i$ and any two units $u,v$ modulo $V$. The map $\mathbf x\mapsto(vu^{-1})\mathbf x$ is a bijection from the solutions with $x_i=u$ to those with $x_i=v$, since it multiplies $G(\mathbf x)$ by the unit $(vu^{-1})^k$. Thus each unit occurs equally often as the $i$th coordinate, with probability $1/\varphi(V)$.
\end{proof}

\begin{lemma}[Additive large sieve]\label{lem:additive-large-sieve}
Let $N$ be a positive integer and $T\ge2$. For any complex coefficients $c_1,\ldots,c_N$,
\[
 \sum_{2\le m\le T}\ \sum_{\substack{1\le a<m\\(a,m)=1}}
 \left|\sum_{j=1}^N c_j e(ja/m)\right|^2
 \ll (N+T^2)\sum_{j=1}^N |c_j|^2,
\]
with an absolute implied constant.
\end{lemma}
This is the large sieve of Montgomery and Vaughan~\cite[Theorem~1, (1.4)]{MV}, applied to the reduced fractions of denominator at most $T$, whose spacing modulo one is at least $T^{-2}$.

Fix $d\in\mathcal D_*$ and divide the selected multiples of $d$ by $d$. This gives the set
\[
 X_d=\{b/d:b\in B,\ d\mid b\}\subseteq[\lfloor n/d\rfloor],
 \qquad |X_d|=\beta_d n/d>0.
\]
For any positive integer $V$, compare the residue distribution of a uniform element of $X_d$ with the uniform distribution modulo $V$. Let $f_V(t)$ be their density ratio at residue $t$. Thus
\[
 f_V(t)=\frac{V}{|X_d|}\,\#\{u\in X_d:u\equiv t\pmod V\}.
\]
We measure the deviation from uniformity by
\[
 Z_d(V)=\frac1V\sum_{t\bmod V}|f_V(t)-1|^2.
\]
We show that a typical admissible modulus containing $d$ has $Z_d((M/d)^k)$ small. Write $F_d(t)=|X_d|^{-1}\sum_{x\in X_d}e(xt)$. Since $f_V(t)/V$ is the proportion of elements of $X_d$ congruent to $t$ modulo $V$, grouping the elements of $X_d$ by residue class gives
\[
 \frac1V\sum_{t\bmod V}f_V(t)e(ht/V)
 =\frac1{|X_d|}\sum_{x\in X_d}e(hx/V)=F_d(h/V).
\]
At $h=0$ this coefficient equals $1$. By orthogonality, the constant function $1$ has Fourier coefficient $1$ at $h=0$ and $0$ elsewhere. Thus subtracting $1$ from $f_V$ removes precisely the zero frequency, and Parseval on $\Z/V\Z$ gives
\[
 Z_d(V)=\frac1V\sum_{t\bmod V}|f_V(t)-1|^2
       =\sum_{h=1}^{V-1}|F_d(h/V)|^2.
\]
To group these frequencies by their reduced denominators, write $g=\gcd(h,V)$, so that $h/V=a/m$ with $a=h/g$ and $m=V/g$. Conversely, every $m\mid V$ with $m>1$ and every $1\le a<m$ coprime to $m$ give exactly one such frequency, namely $h=a(V/m)$. Hence
\begin{equation}\label{eq:conductor}
 Z_d(V)=\sum_{\substack{m\mid V\\m>1}}
        \sum_{\substack{a\bmod m\\(a,m)=1}} |F_d(a/m)|^2.
\end{equation}
We now condition on $d\mid M$ and put $V=(M/d)^k$, $T=n^{1/4}$, and let $\mathcal A=\{M^k\le T\}$ be the event that $M$ is admissible. On $\mathcal A$ we have $V\le T$. For a fixed reduced fraction $a/m$, the quantity $|F_d(a/m)|^2$ depends only on $X_d$, and it appears in~\eqref{eq:conductor} exactly when $m\mid V$. Taking the conditional expectation term by term gives
\[
 \E\big[\1_{\mathcal A}Z_d(V)\mid d\mid M\big]
 =\sum_{1<m\le T}
   \PP\big(\mathcal A\cap\{m\mid V\}\,\big|\,d\mid M\big)
   \sum_{\substack{1\le a<m\\(a,m)=1}} |F_d(a/m)|^2.
\]
The weight of a denominator $m$ is at most the conditional probability that $m\mid V$. Since $M$ is squarefree, this event is impossible if a prime dividing $m$ divides $d$, lies outside $\mathcal P$, or occurs in $m$ with exponent greater than $k$. In all other cases $m\mid V$ holds exactly when every prime dividing $m$ is selected. These selections remain independent after conditioning on $d\mid M$, so their joint probability is $\prod_{p\mid m}q_p$. Since $m>1$ has at least one prime factor and $q_p\le D/z<1$, this product is at most $D/z$. Intersecting with $\mathcal A$ can only decrease the weight.

To estimate the sum over reduced fractions, apply Lemma~\ref{lem:additive-large-sieve} with
\[
 N=\lfloor n/d\rfloor,\qquad T=n^{1/4},\qquad
 c_j=\frac{\1_{X_d}(j)}{|X_d|}\quad(1\le j\le N).
\]
Since $X_d\subseteq[N]$, the exponential sum in the lemma is exactly
$\sum_{j=1}^N c_j e(ja/m)=F_d(a/m)$. There are $|X_d|$ nonzero coefficients, each equal to $1/|X_d|$, so $\sum_{j=1}^N|c_j|^2=1/|X_d|$. The lemma thus gives
\[
 \sum_{2\le m\le T}\ \sum_{\substack{1\le a<m\\(a,m)=1}}|F_d(a/m)|^2
 \ll \frac{N+T^2}{|X_d|}
 \ll \frac{n/d}{|X_d|}=\frac1{\beta_d}.
\]
Here $T^2=n^{1/2}\le n/d$ for large $n$, since $d\le Y^r\le n^{8/L}$, and $|X_d|=\beta_d n/d$. Multiplying this estimate by the uniform upper bound $D/z$ for the conditional probability of each denominator gives
\begin{equation}\label{eq:mix}
 \E\big[\1_{\mathcal A}Z_d(V)\mid d\mid M\big]
 \ll \frac{D}{z\beta_d}=o(1).
\end{equation}
The final $o(1)$ is uniform on $\mathcal D_*$ because $D/(z\beta_d)\le\exp(L-L^3/2)$.

\begin{proof}[Completion of the proof of Proposition~\ref{prop:sample}]
Call $d\mid M$ good for this sample if $M$ is admissible and $Z_d(V)\le 1/(64k)$. We first bound the chance of this event for each prescribed $d\in\mathcal D_*$, then count the tuples arising from all good divisors of a single sample. Condition on $d\mid M$. On an admissible sample with $Z_d(V)>1/(64k)$, the nonnegative random variable $\1_{\mathcal A}Z_d(V)$ exceeds $1/(64k)$. Markov's inequality and~\eqref{eq:mix} therefore give
\[
 \PP\!\left(\mathcal A\cap\{Z_d(V)>1/(64k)\}\,\middle|\,d\mid M\right)
 \le 64k\,\E\big[\1_{\mathcal A}Z_d(V)\mid d\mid M\big]=o(1).
\]
For all sufficiently large $n$ this probability is at most $1/4$, uniformly in $d\in\mathcal D_*$. By~\eqref{eq:admissible} and the bound following it, $\PP(\mathcal A\mid d\mid M)\ge 3/4$. Subtracting the admissible samples that exceed the threshold gives
\[
 \PP(d\text{ is good}\mid d\mid M)\ge \frac34-\frac14=\frac12.
\]
Finally, $\PP(d\mid M)=q_d$, so
\[
 \PP(d\text{ is present and good})
 =q_d\,\PP(d\text{ is good}\mid d\mid M)\ge q_d/2.
\]

Fix an admissible sample $M$ and a good divisor $d$, and write $V=(M/d)^k$. Let $E$ be the set of residues $t\bmod V$ for which $f_V(t)<1/2$. Each $t\in E$ contributes at least $1/4$ to $\sum_t|f_V(t)-1|^2$, so $|E|/V\le 4Z_d(V)$. To use Lemma~\ref{lem:units}, we need the proportion of these residues among the units. The unit group has size $\varphi(V)$, and
\[
 \frac{\varphi(V)}{V}
 =\prod_{p\mid M/d}(1-1/p)
 \ge 1-\sum_{p\mid M/d}\frac1p
 \ge 1-\frac{D}{z}\ge\frac12,
\]
since $M$ has at most $D$ prime factors, each larger than $z$. If $\mathbf x$ is uniform on $\Gamma(V)$, Lemma~\ref{lem:units} says that $x_i$ is uniform on the units for each $i$. Hence
\[
 \PP(x_i\in E)
 =\frac{|E\cap(\Z/V\Z)^\times|}{\varphi(V)}
 \le \frac{|E|}{V}\,\frac{V}{\varphi(V)}
 \le 8Z_d(V).
\]
The union bound now gives $\PP(\exists i:\ x_i\in E)\le 8kZ_d(V)\le 1/8$, by the definition of a good divisor. Thus at least $7/8$ of the points of $\Gamma(V)$ satisfy $f_V(x_i)\ge 1/2$ for every $i$. A proportion of $1/2$ suffices below.

For each such point $\mathbf x$, we count the ordered tuples $(u_1,\ldots,u_k)\in X_d^k$ that reduce to $\mathbf x$ modulo $V$. By the definition of $f_V$, the number of choices in coordinate $i$ is
\[
 \#\{u\in X_d:u\equiv x_i\pmod V\}
 =\frac{|X_d|}{V}f_V(x_i)\ge \frac{|X_d|}{2V}.
\]
Every combination of these choices is a lift, since the congruence $\sum_i\sigma_i u_i^k\equiv0\pmod V$ already holds for the residue vector. Thus the coordinate counts multiply, even if some residues coincide. Distinct residue vectors have disjoint sets of lifts. Lemma~\ref{lem:units} therefore gives at least
\[
 \frac{|\Gamma(V)|}{2}\left(\frac{|X_d|}{2V}\right)^k
 \gg_k \frac{|X_d|^k}{V}
 =\frac{(\beta_d n/d)^k}{(M/d)^k}
 =\frac{n^k}{M^k}\,\beta_d^k
\]
ordered lifts in total.

Each lift gives a tuple in $B^k$ by setting $b_i=du_i$. Multiplying the congruence by $d^k$ shows that $M^k=d^kV$ divides $\sum_i\sigma_i b_i^k$. Moreover, $u_i$ reduces to a unit modulo $V$, so $\gcd(u_i,M/d)=1$ and $\gcd(b_i,M)=d$. The first coordinate $b_1$ thus determines $d$ for this sample, and for fixed $d$ the tuple $(b_1,\ldots,b_k)$ determines its lift by division by $d$. We may sum the lower bounds over all good $d\in\mathcal D_*$ without counting a tuple twice. Applying~\eqref{eq:signed-upper} with $Q=M^k\le n$ gives
\[
 \frac{n^k}{M^k}
 \sum_{\substack{d\in\mathcal D_*\\ d\text{ present and good}}}\beta_d^k
 \ll_k \frac{n^k}{M^k}.
\]
After cancellation, the sum over good divisors is $O_k(1)$ with a constant independent of $M$. This bound also holds for an inadmissible sample, for which the sum is empty. Taking expectations and using the probability bound just proved yields
\[
 \frac12\sum_{d\in\mathcal D_*}q_d\beta_d^k
 \le \sum_{d\in\mathcal D_*}\beta_d^k\,\PP(d\text{ is present and good})
 = \E\!\sum_{\substack{d\in\mathcal D_*\\ d\text{ present and good}}}\beta_d^k
 \ll_k 1.
\]
This proves Proposition~\ref{prop:sample}.
\end{proof}

\subsection{Counting the roots}
For $p\in\mathcal P$ put
\[
 a_p=\frac1L\left(\frac{\kappa D}{\log p}\right)^{1/k},
 \qquad
 W(b)=\prod_{\substack{p\in\mathcal P\\p\mid b}}(1+a_p).
\]
For each squarefree product $d$ of primes in $\mathcal P$, set $a_d=\prod_{p\mid d}a_p$, with $a_1=1$. Let $\omega(b)=\#\{p\in\mathcal P:p\mid b\}$. To bound $|B|$, separate the roots according to whether $W(b)\ge D$ and whether $\omega(b)\le r$. A root satisfying both conditions contributes at least $D$ to the sum of $W$ over roots with $\omega(b)\le r$. For the other roots it suffices to count all integers in $[n]$ that fail either condition. Thus
\[
 \frac{|B|}{n}
 \le \frac1{nD}\sum_{\substack{b\in B\\\omega(b)\le r}}W(b)
  +\PP_{b\in[n]}\!\big(\omega(b)>r\big)
  +\PP_{b\in[n]}\!\big(W(b)<D\big).
\]
Here $b$ is uniform on $[n]$ in both probabilities. The last probability is at least of order $1/\log n$, since every prime $Y<b\le n$ has $W(b)=1$, while $\pi(n)\gg n/\log n$ and $Y=n^{1/L^2}=o(n/\log n)$.

To bound the first term we use Proposition~\ref{prop:sample} to control the divisor sum that arises on expanding $W$. For $d\in\mathcal D_*$ write $a_d\beta_d/d$ as the product of $q_d^{1/k}\beta_d$ and $a_d/(d q_d^{1/k})$. H\"older's inequality gives
\[
 \sum_{d\in\mathcal D_*}\frac{a_d\beta_d}{d}
 \le \left(\sum_{d\in\mathcal D_*}q_d\beta_d^k\right)^{1/k}
     \left(\sum_{d\in\mathcal D_*}
       \left(\frac{a_d}{d q_d^{1/k}}\right)^{k/(k-1)}\right)^{1-1/k}.
\]
The first factor is $O_k(1)$ by the proposition. To see why the weights $a_p$ control the second, observe that $a_p^k/(pq_p)=L^{1-k}$. Thus each prime $p\mid d$ contributes
\[
 \left(\frac{a_p}{p q_p^{1/k}}\right)^{k/(k-1)}
 =\frac1p\left(\frac{a_p^k}{p q_p}\right)^{1/(k-1)}
 =\frac1{Lp}.
\]
Extending the sum to all squarefree products of primes from $\mathcal P$ bounds it by $\prod_{p\in\mathcal P}(1+1/(Lp))\le \exp(H/L)\le \ee^2$.

For $d\in\mathcal D\setminus\mathcal D_*$ we use $\beta_d<\exp(-L^3/2)$. Each $d\in\mathcal D$ is a product of at most $r$ primes, so the expansion of $(1+\sum_{p\in\mathcal P}a_p/p)^r$ contains its weight $a_d/d$ at least once. Since $a_p\le D^{1/k}$,
\[
 \sum_{d\in\mathcal D}\frac{a_d}{d}
 \le(1+D^{1/k}H)^r=\exp(O_k(L^2)).
\]
Since $r\le8L$ and $\log(1+D^{1/k}H)=O_k(L)$, the contribution from these $d$ is at most $\exp(-L^3/2+O_k(L^2))=o(1)$. In particular,
$\sum_{d\in\mathcal D}a_d\beta_d/d\ll_k1$.

If $\omega(b)\le r$, expanding $W(b)$ gives exactly $\sum_{d\in\mathcal D,\ d\mid b}a_d$. Interchanging the sums and then dropping the restriction $\omega(b)\le r$ gives
\[
 \frac1n\sum_{\substack{b\in B\\\omega(b)\le r}}W(b)
 \le \sum_{d\in\mathcal D}a_d\frac{|B\cap d\Z|}{n}
 =\sum_{d\in\mathcal D}\frac{a_d\beta_d}{d}\ll_k1.
\]
After division by $D$, this bounds the first term by $O_k(1/D)$.

For the second term, use the exponential moment of $\omega(b)$. The quantity $2^{\omega(b)}$ counts the squarefree divisors of $b$ supported on $\mathcal P$. For each such divisor $d$, the proportion of multiples of $d$ in $[n]$ is $\lfloor n/d\rfloor/n\le1/d$. Hence
\[
 \E_{b\in[n]}2^{\omega(b)}\le\prod_{p\in\mathcal P}(1+1/p)\le \ee^H,
 \qquad
 \PP_{b\in[n]}(\omega(b)>r)\le 2^{-r}\ee^H\ll D^{-3}.
\]
Indeed, $r\ge8L-1$ and $H\le2L$, so $2^{-r}\ee^H\le 2\exp(-(8\log 2-2)L)\ll D^{-3}$.

It remains to bound the number of integers with $W(b)<D$. Put $\lambda=L^{-1/2}$. A prime $p\in\mathcal P$ contributes $(1+a_p)^{-\lambda}$ to $W(b)^{-\lambda}$ when $p\mid b$, and $1$ otherwise. Thus Lemma~\ref{lem:brun} applies with $X=n$, $R=Y$, the local condition $p\mid b$, and $t_p=1-(1+a_p)^{-\lambda}$ for $p\in\mathcal P$. Take the local sets empty at all other primes. The total local proportion is $H\le2L$, and $L\log Y=D/L=o(D)$. We obtain
\begin{align*}
 \E_{b\in[n]} W(b)^{-\lambda}
 &\le \prod_{p\in\mathcal P}\left(1-\frac{1-(1+a_p)^{-\lambda}}{p}\right)+O(D^{-3})\\
 &\le \exp\!\left(-H+\sum_{p\in\mathcal P}\frac{(1+a_p)^{-\lambda}}p\right)+O(D^{-3}).
\end{align*}
To estimate the sum, use $(1+a_p)^{-\lambda}\le a_p^{-\lambda}$. The definition of $a_p$ gives
\[
 \sum_{p\in\mathcal P}\frac{(1+a_p)^{-\lambda}}p
 \le L^\lambda\kappa^{-\lambda/k}
 \sum_{p\in\mathcal P}\frac{(\log p/D)^{\lambda/k}}{p}.
\]
The prefactor is $O_k(1)$ since $L^\lambda=\exp((\log L)/\sqrt L)$. Group the primes according to $De^{-j-1}<\log p\le De^{-j}$ for $j\ge0$. In each group $\log\log p$ ranges over an interval of length one, so Mertens' theorem bounds the reciprocal prime sum by an absolute constant. The other factor satisfies $(\log p/D)^{\lambda/k}\le\exp(-j\lambda/k)$. Summing over the groups gives
\[
 \sum_{p\in\mathcal P}\frac{(1+a_p)^{-\lambda}}p
 \ll_k\sum_{j\ge0}e^{-j\lambda/k}
 =\frac1{1-e^{-\lambda/k}}\ll_k\frac1\lambda.
\]

On $W(b)<D$ we have $W(b)^{-\lambda}>D^{-\lambda}$. Applying Markov's inequality to the sieve bound gives
\[
 \PP_{b\in[n]}(W(b)<D)
 \le D^\lambda\E W(b)^{-\lambda}
 \le \exp\!\big(-H+\lambda L+O_k(1/\lambda)\big)
     +O\!\left(\exp(-3L+\lambda L)\right).
\]
The choice $\lambda=L^{-1/2}$ balances $\lambda L$ and $1/\lambda$, both equal to $\sqrt L$. Since $H=L-5\log L+O(1)$ by~\eqref{eq:prime-mass}, the right side is at most $\exp(-L+O_k(\sqrt L))$.

Substituting the three estimates in the initial bound and using $|A|=|B|$ gives
\[
 \frac{|A|}{n}
 \ll_k D^{-1}+D^{-3}+\exp(-L+O_k(\sqrt L))
 \ll_k \frac{1}{\log n}\exp\!\big(O_k(\sqrt{\log\log n})\big).
\]
Absorbing the implied multiplicative constant into the exponential proves Theorem~\ref{thm:B_k-sets-of-kth-powers}.

\section{Arithmetic progressions in the squares}\label{sq:construction}
Every solution of $x^2+y^2=2z^2$ in positive integers has the form $(x,y,z)=g(a,b,c)$, where $g=\gcd(x,y,z)$ and $\gcd(a,b,c)=1$. We call $c$ the primitive middle root. The example $1^2+7^2=2\cdot5^2$ illustrates the two prime classes used in the construction. If $p\equiv5\pmod8$ divides $a$, then $b^2\equiv2c^2\pmod p$. Since $2$ is a quadratic nonresidue, this forces $p$ to divide both $b$ and $c$, contrary to primitivity. The same argument applies to $b$. If $p\equiv7\pmod8$ divides $c$, then $a^2\equiv-b^2\pmod p$. Now $-1$ is a quadratic nonresidue, so both endpoints would be divisible by $p$. Thus primes in the first class can divide only the primitive middle root, and primes in the second can divide only the primitive endpoints. These prime restrictions were also the starting point of the construction by Gyarmati and Ruzsa~\cite[Lemmas~1--3]{GR}. Departing from their argument, let us now count these primes appearing in $a$, $b$ and $c$ in the following weighted form.

\subsection{A weighted count of prime factors}
Let $w(t)=(\log\log t)^{-3/4}$ for $t\ge5$, and define a completely additive function by
\[
 H(m)=\sum_p \alpha_p v_p(m),\qquad
 \alpha_p=\begin{cases}
 w(p),&p\equiv5\pmod8,\\
 -w(p),&p\equiv7\pmod8,\\
 0,&\text{otherwise}.
 \end{cases}
\]
Complete additivity gives $H(ga)=H(g)+H(a)$ and likewise for $gb,gc$. Thus the common factor cancels in $2H(z)-H(x)-H(y)$. The prime restrictions above give
\begin{align*}
 2H(z)-H(x)-H(y)
 &=2\sum_{p\equiv5\ (8)}w(p)v_p(c)\\
 &\quad+\sum_{p\equiv7\ (8)}w(p)\bigl(v_p(a)+v_p(b)\bigr).
\end{align*}
Write
\[
 D(a,b,c)=\sum_{p\equiv5\ (8)}v_p(c)
         +\sum_{p\equiv7\ (8)}\bigl(v_p(a)+v_p(b)\bigr).
\]
Each prime counted here is at most $\sqrt2\,c$, since $a^2+b^2=2c^2$. As $w$ is decreasing, each occurrence contributes at least $w(5c)$ to the preceding display for $2H(z)-H(x)-H(y)$. If the three $H$-values lie in the same unit interval, then $H(z)-H(x)$ and $H(z)-H(y)$ are each at most one. Consequently
\[
 w(5c)D(a,b,c)\le 2H(z)-H(x)-H(y)\le 2,
\]
which gives
\begin{equation}\label{sq:defect}
 D(a,b,c)\le 2(\log\log(5c))^{3/4}.
\end{equation}
Let $\mathcal C$ be the set of $c$ occurring in a nonconstant primitive triple satisfying~\eqref{sq:defect}. Since $a^2+b^2=2$ in positive integers forces $a=b=1$, we have $1\notin\mathcal C$. We shall discard multiples of large $c\in\mathcal C$. The next proposition bounds the proportion removed by the tail of a convergent reciprocal sum.

\begin{proposition}\label{sq:exceptional}
For $T\ge3$ the number of $c\in\mathcal C$ up to $T$ is $O(T/(\log T)^{9/8})$. Consequently $\sum_{c\in\mathcal C}1/c<\infty$.
\end{proposition}

\begin{proof}
It suffices to prove the estimate for large $T$, since smaller $T$ can be absorbed into the implicit constant. For a nonconstant primitive triple witnessing $c\in\mathcal C$, the endpoints $a,b$ are odd. Indeed, they have the same parity, and if both were even then so would be $c$. They are coprime because any common odd prime would also divide $c$. Order the endpoints so that $a>b$, and set $s=(a+b)/2$ and $t=(a-b)/2$. Then $s^2+t^2=(a^2+b^2)/2=c^2$, and any common divisor of $s,t$ divides both $a=s+t$ and $b=s-t$. Hence $(s,t,c)$ is a primitive Pythagorean triple. Its legs are $u^2-v^2$ and $2uv$ in some order, so taking their sum and their absolute difference gives
\[
 c=u^2+v^2,\qquad a=F_+(u,v),\qquad b=|F_-(u,v)|,\qquad
 F_\pm(u,v)=u^2-v^2\pm2uv,
\]
where $u>v>0$ are coprime and of opposite parity~\cite[Lemma~4]{GR}. Put $X=\lfloor\sqrt T\rfloor$. Since $u^2+v^2=c$, every witness with $c\le T$ lies in $[X]^2$. For an upper bound we may count all parameter pairs in the box that satisfy the necessary local conditions below.

For $p\equiv5\pmod8$, the congruence $u^2+v^2=0\pmod p$ describes two lines, since $-1$ is a square. For $p\equiv7\pmod8$, the congruence $F_+F_-=0\pmod p$ describes four lines. Indeed, $F_\pm=2u^2-(u\mp v)^2$ and $2$ is a square. A common zero of $F_+$ and $F_-$ satisfies $4uv=F_+-F_-=0$. Substituting $u=0$ or $v=0$ forces both coordinates to vanish. Let $E_p$ consist of the nonzero points on these lines, and put $E_p=\varnothing$ for all other primes. A primitive parameter pair always avoids the origin modulo $p$, since $\gcd(u,v)=1$. Each line has exactly $p-1$ nonzero points, and these sets are disjoint for distinct lines. Hence
\[
 g_p=\frac{|E_p|}{p^2}=\begin{cases}
 2(p-1)/p^2,&p\equiv5\pmod8,\\
 4(p-1)/p^2,&p\equiv7\pmod8,\\
 0,&\text{otherwise}.
 \end{cases}
\]
Mertens' theorem in arithmetic progressions~\cite{W} gives reciprocal prime sum $\tfrac14\log\log R+O(1)$ in each of the classes $5,7\pmod 8$. Since $(p-1)/p^2=1/p-1/p^2$ and $\sum_p p^{-2}<\infty$, it follows that
\begin{equation}\label{eq:sieve-dimension}
 \sum_{p\le R}g_p=\left(\frac24+\frac44\right)\log\log R+O(1)
 =\frac32\log\log R+O(1).
\end{equation}

Choose $(u,v)$ uniformly in $[X]^2$, write $L=\log\log X$, set $R=X^{1/L^2}$, and let $J_R$ be the number of hits in $E_p$ for $p\le R$. For a pair witnessing $c\in\mathcal C$, a hit at $p\equiv5\pmod8$ gives $p\mid c$, while a hit at $p\equiv7\pmod8$ gives $p\mid ab$. Hence each hit contributes at least one to $D(a,b,c)$, and~\eqref{sq:defect} gives $J_R\le h_T=2(\log\log(5T))^{3/4}$ for $c\le T$.

The exponent $3/2$ in~\eqref{eq:sieve-dimension} lets us save more than one power of $\log R$. Use the marking probability $4/5$ at each prime, so $(4/5)(3/2)=6/5>1$. The factor in Lemma~\ref{lem:brun} is then $1/5$ on a hit and $1$ on a miss, giving the product $5^{-J_R}$. Lemma~\ref{lem:brun} applies because $L\log R=(\log X)/L=o(\log X)$ and, by~\eqref{eq:sieve-dimension}, $\sum_{p\le R}g_p\le2L$ for large $X$. Using $1-u\le e^{-u}$ in its product bound gives
\[
 \E\,5^{-J_R}\ll \exp\!\left(-\tfrac45\sum_{p\le R}g_p\right)+(\log X)^{-3}
 \ll (\log R)^{-6/5}.
\]
On $J_R\le h_T$ we have $5^{-J_R}\ge5^{-h_T}$, so Markov's inequality gives
\[
 \PP(J_R\le h_T)\le 5^{h_T}\E\,5^{-J_R}\ll 5^{h_T}(\log R)^{-6/5}.
\]
Here $L=\log\log T+O(1)$ since $X=\lfloor\sqrt T\rfloor$. Thus $h_T=o(\log\log T)$ and $\log\log R=L-2\log L=(1+o(1))\log\log T$. The displayed bound is therefore $(\log T)^{-6/5+o(1)}$.

Each exceptional $c\le T$ has at least one witnessing pair with $J_R\le h_T$, and a pair determines its value $c=u^2+v^2$. Hence
\[
 |\mathcal C\cap[1,T]|\le X^2\PP(J_R\le h_T)
 \ll T(\log T)^{-6/5+o(1)}\ll T(\log T)^{-9/8},
\]
as $9/8<6/5$. On $2^j<c\le2^{j+1}$ each term $1/c$ is at most $2^{-j}$, so the reciprocal sum on this interval is $O(2^{-j}2^{j+1}/j^{9/8})=O(j^{-9/8})$. Summing over $j\ge1$ proves convergence.
\end{proof}

\subsection{The density of the color classes}
For each integer $m$ we retain, its color will record the unit interval containing $H(m)$ and its valuations at finitely many primes. To compute the densities of these classes, we first record the distribution theorem for additive functions.

\begin{lemma}[Erd\H os--Wintner]\label{lem:erdos-wintner}
Let $f:\N\to\mathbb R$ be additive, meaning that $f(ab)=f(a)+f(b)$ whenever $\gcd(a,b)=1$. Then $f$ has a limiting probability distribution $\mu$ on $\mathbb R$ if and only if the following three series converge:
\[
 \sum_{|f(p)|>1}\frac1p,\qquad
 \sum_{|f(p)|\le1}\frac{f(p)}p,\qquad
 \sum_{|f(p)|\le1}\frac{f(p)^2}p,
\]
where $p$ runs through the primes in increasing order. Here a limiting distribution means that for every bounded interval $I$ whose endpoints have zero $\mu$-mass,
\[
 \lim_{N\to\infty}\frac1N\#\{m\le N:f(m)\in I\}=\mu(I).
\]
When the limit law exists, it has no atoms if and only if $\sum_{f(p)\ne0}1/p$ diverges.
\end{lemma}
The existence and continuity criteria are given in~\cite[\S8(i) and \S13(v)]{EW}.

In our case $H(p)=\alpha_p\to0$, so only finitely many primes have $|H(p)|>1$. To check the signed series, let
\[
 B(T)=\sum_{\substack{p\le T\\p\equiv5\ (8)}}\frac1p
      -\sum_{\substack{p\le T\\p\equiv7\ (8)}}\frac1p.
\]
Mertens' theorem in arithmetic progressions gives $B(T)=O(1)$, since both sums have the same main term $\tfrac14\log\log T$. By partial summation,
\[
 \sum_{p\le T}\frac{\alpha_p}{p}=w(T)B(T)-\int_5^T B(u)w'(u)\,du.
\]
Since $B$ is bounded and $w$ decreases to zero, the boundary term vanishes in the limit and $\int_5^\infty |B(u)w'(u)|\,du\ll w(5)$. For the series of squares, the primes in each range $j\le\log\log p<j+1$ have bounded reciprocal sum. On this range $\alpha_p^2\le j^{-3/2}$ for $j\ge1$, so $\sum_p\alpha_p^2/p<\infty$. Lemma~\ref{lem:erdos-wintner} therefore gives a limit law $\mu$ for $H$. It has no atoms, since $H(p)\ne0$ for every $p\equiv5\pmod8$ and the reciprocals of these primes have divergent sum.

Take $I_j=[j,j+1)$ for $j\in\Z$. For any fixed $r\ge1$, the set of multiples of $r$ with $H$-value in $I_j$ has density
\begin{equation}\label{eq:shifted-density}
 d\{m:r\mid m,\ H(m)\in I_j\}=\frac1r\mu(I_j-H(r)).
\end{equation}
Indeed, writing $m=r\ell$ gives $H(m)=H(r)+H(\ell)$ by complete additivity. Of the $\lfloor N/r\rfloor$ possible $\ell$, a proportion tending to $\mu(I_j-H(r))$ satisfies the interval condition, since the translated endpoints have zero $\mu$-mass. Dividing the count by $N$ gives~\eqref{eq:shifted-density}.

\begin{proof}[Proof of Theorem~\ref{thm:3-ap-squares-almost-not-partition-regular}]
We may assume $0<\varepsilon<1$. By Proposition~\ref{sq:exceptional}, choose $T$ so that $\sum_{c\in\mathcal C,\,c>T}1/c<\varepsilon/3$. Discard every multiple of one of these $c$. In $[N]$ the number discarded is at most $\sum_{c\in\mathcal C,\,c>T}\lfloor N/c\rfloor$, so its proportion is at most $\sum_{c\in\mathcal C,\,c>T}1/c$ for every $N$.

For each $c\in\mathcal C$ with $c\le T$, choose one prime divisor $p_c$. Let $P$ be the finite set of primes chosen. Fix $K$ large enough that $\sum_{p\in P}p^{-K}<\varepsilon/3$, and discard the multiples of $p^K$ for $p\in P$. Finally choose $J\in\N$ so that $\mu([-J,J))>1-\varepsilon/3$. Such a $J$ exists because these intervals increase to $\mathbb R$ and $\mu$ is a probability measure. Retain only those integers with $H(m)\in[-J,J)$, a union of the $2J$ intervals $I_{-J},\ldots,I_{J-1}$. Color each retained integer $m$ by its interval and by the vector $(v_p(m))_{p\in P}$. There are at most $2J K^{|P|}$ classes, since each recorded valuation lies in $\{0,\ldots,K-1\}$.

We first check that the squares from each color class contain no nonconstant three-term progression. Suppose $x^2+y^2=2z^2$ with $x,y,z$ in one class. Write $(x,y,z)=g(a,b,c)$ with $\gcd(a,b,c)=1$, and suppose the solution is nonconstant. The three values $H(x),H(y),H(z)$ lie in the same unit interval, so~\eqref{sq:defect} puts the primitive middle root $c$ in $\mathcal C$. If $c>T$, then $z=gc$ is one of the discarded multiples of $c$. If $c\le T$, the chosen prime $p_c$ divides $c$. It cannot divide $a$, since $a^2+b^2=2c^2$ would then force $p_c\mid b$, contrary to primitivity. Thus
\[
 v_{p_c}(x)=v_{p_c}(g),\qquad v_{p_c}(z)=v_{p_c}(g)+v_{p_c}(c)>v_{p_c}(g).
\]
As $p_c\in P$, the color records this valuation. In either case $x,y,z$ cannot all belong to the class.

It remains to prove that the classes have natural densities and that their densities sum to at least $1-\varepsilon$. Fix one of the chosen intervals $I_j$ and one valuation vector $(e_p)_{p\in P}$ with $0\le e_p<K$. The corresponding class $S$ consists precisely of the integers $m$ satisfying
\[
 H(m)\in I_j,\qquad v_p(m)=e_p\ \ (p\in P),\qquad
 c\nmid m\ \ (c\in\mathcal C,\ c>T).
\]
Only the last condition involves infinitely many exclusions. For $U>T$, let $S_U$ be the larger class obtained by imposing that condition only for $T<c\le U$.

To compute $d(S_U)$, put $h=\prod_{p\in P}p^{e_p}$. Prescribing the valuations amounts to requiring $h\mid m$ and forbidding $p^{e_p+1}\mid m$ for every $p\in P$. Thus the finite set of forbidden divisors for $S_U$ is
\[
 \mathcal F_U=\{p^{e_p+1}:p\in P\}\cup\{c\in\mathcal C:T<c\le U\}.
\]
For $W\subseteq\mathcal F_U$ let $r_W$ be the least common multiple of $h$ and all members of $W$, with $r_\varnothing=h$. An integer is divisible by $h$ and every member of $W$ precisely when $r_W\mid m$. Inclusion--exclusion in $[N]$, followed by~\eqref{eq:shifted-density} for each of the finitely many terms, therefore gives
\[
 d(S_U)=\sum_{W\subseteq\mathcal F_U}(-1)^{|W|}
           \frac{\mu(I_j-H(r_W))}{r_W}.
\]

Now $S\subseteq S_U$, and any $m\in S_U\setminus S$ must be divisible by some $c\in\mathcal C$ with $c>U$. Consequently, for every $N$,
\[
 0\le\frac{|S_U\cap[N]|-|S\cap[N]|}{N}
 \le\sum_{\substack{c\in\mathcal C\\c>U}}\frac{\lfloor N/c\rfloor}{N}
 \le\sum_{\substack{c\in\mathcal C\\c>U}}\frac1c.
\]
For fixed $U$, the proportion of $S_U$ tends to $d(S_U)$ as $N\to\infty$. Thus the upper and lower limits of $|S\cap[N]|/N$ differ by at most the last reciprocal sum. Proposition~\ref{sq:exceptional} makes this bound tend to zero as $U\to\infty$, proving that $S$ has natural density.

Finally let $I=[-J,J)$. Every integer outside the retained classes is a multiple of some $c\in\mathcal C$ with $c>T$, a multiple of some $p^K$ with $p\in P$, or has $H(m)\notin I$. The first two sets have proportions in every $[N]$ bounded by their respective reciprocal sums. The third has density $1-\mu(I)$ by~\eqref{eq:shifted-density} with $r=1$. Since the retained classes are finite in number and disjoint, the union bound gives
\[
 \sum_S d(S)\ge
 1-\sum_{\substack{c\in\mathcal C\\c>T}}\frac1c
   -\sum_{p\in P}\frac1{p^K}-(1-\mu(I))
 \ge 1-\varepsilon
\]
by the choices of $T$, $K$, and $J$.
\end{proof}

\section{A construction for all degrees}\label{sec:all-degrees}

Our aim here is modest. For squares, the simple construction below falls well short of the positive density obtained in Section~\ref{sq:construction}. Its appeal is that it works for every $k\ge2$. The trick is to use the same prime $p$ twice, first modulo $p$ and then modulo $p^2$.

Let $r_k(M)$ and $F_k(n)$ denote the largest sizes of subsets of $[M]$ and $P_k(n)$, respectively, in which every solution to~\eqref{eq:mean} is diagonal. The theorem of Koml\'os, Sulyok, and Szemer\'edi~\cite{KSS}, in the form given by Ruzsa~\cite[Theorem~4.4]{RuzsaII}, shows that every set of $n$ integers contains such a subset of size $\gg_k r_k(n)$. For the $k$th powers we can replace the density $r_k(n)/n$ by the density at $\lceil\sqrt n\rceil$.

\begin{proposition}\label{thm:all-degrees}
For every fixed $k\ge2$ and every $n\ge1$, we have
\[
 F_k(n)\gg_k n\,\frac{r_k(M)}{M},\qquad M=\lceil\sqrt n\rceil.
\]
\end{proposition}

\begin{proof}
By Bertrand's postulate, choose a prime $kM<p<2kM$. For each nonzero $k$th power modulo $p$, choose one of its roots modulo $p$ with as many representatives in $[n]$ as possible. Let $R$ be the set of integers in $[n]$ lying in the chosen residue classes. Since each power has at most $k$ roots modulo $p$,
\[
 |R|\ge\frac{n-\lfloor n/p\rfloor}{k}\ge\frac{n}{2k}.
\]

Choose $D\subseteq[M]$ of size $r_k(M)$ with only diagonal solutions to~\eqref{eq:mean}. For $t\in\Z/p\Z$, put
\[
 S_t=\{x\in R:x^k\bmod p\in D+t\}.
\]
Each $x\in R$ belongs to exactly $|D|$ of these sets. Thus for some $t$,
\[
 |S_t|\ge\frac{|R||D|}{p}\ge\frac{n\,r_k(M)}{4k^2M}.
\]
We claim that $A=\{x^k:x\in S_t\}$ has the required property.

Suppose that $x_1,\ldots,x_k,w\in S_t$ satisfy
\[
 x_1^k+\cdots+x_k^k=kw^k.
\]
Reducing modulo $p$ and subtracting $kt$ gives $d_1+\cdots+d_k\equiv kd\pmod p$ for some $d_1,\ldots,d_k,d\in D$. Since $kM<p$, this is an equality of integers. Hence $d_1=\cdots=d_k=d$, so all the powers coincide modulo $p$. By our choice of roots, $x_i\equiv w\pmod p$ for every $i$.

Now use the same prime a second time. Since $p\mid x_i-w$, expanding each $x_i^k$ about $w$ gives
\[
 0=\sum_{i=1}^k(x_i^k-w^k)
 \equiv kw^{k-1}\left(\sum_{i=1}^k x_i-kw\right)\pmod{p^2}.
\]
As $p\nmid kw$ and $|\sum_i x_i-kw|<kn<p^2$, we obtain $\sum_i x_i=kw$. Thus the mean of the $k$th powers equals the $k$th power of the mean. Strict convexity forces $x_1=\cdots=x_k=w$.
\end{proof}

Applying Behrend's construction~\cite{Behrend} at $M$ in place of $n$ saves a factor of $\sqrt 2$ in the exponent, without any estimate for the number of solutions in $P_k(n)$.

\begin{corollary}\label{cor:all-degrees}
For every fixed $k\ge2$, as $n\to\infty$,
\[
 F_k(n)\ge n\exp\!\left(-(2\sqrt{\log k}+o(1))\sqrt{\log n}\right).
\]
\end{corollary}

\begin{proof}
Take $d=\lfloor\sqrt{2\log M/\log k}\rfloor$ and $q=\lfloor M^{1/d}/k\rfloor$. Among the vectors in $\{0,\ldots,q-1\}^d$, at least $q^d/(dq^2)$ have the same squared Euclidean norm. Map these vectors into $[M]$ by
\[
 (u_0,\ldots,u_{d-1})\longmapsto 1+\sum_{j=0}^{d-1}u_j(kq)^j.
\]
After cancelling the shifts by $1$ in~\eqref{eq:mean}, there are no carries in base $kq$. Thus a solution would express one of our vectors as the average of $k$ others on the same sphere. Strict convexity of the squared norm forces all the vectors to coincide. Hence $r_k(M)\ge q^d/(dq^2)$, giving
\[
 \log\frac{M}{r_k(M)}
 \le d\log k+\frac{2\log M}{d}+O_k(\log d)
 =\bigl(2\sqrt{2\log k}+o(1)\bigr)\sqrt{\log M}.
\]
The result follows from Proposition~\ref{thm:all-degrees} since $\log M=\tfrac12\log n+o(1)$.
\end{proof}

\medskip
\noindent\textbf{Remark.}
For $k\geq 3$, one can obtain further minor improvements by combining the construction of this section with a counting argument in the spirit of O'Bryant~\cite{OB}. We omit the details.

\section{Distinct sums of high powers}\label{sec:high-powers}

The proof of Theorem~\ref{thm:high-powers} starts with an observation from Section~\ref{sq:construction}. Suppose $x^2+y^2=2z^2$ and write $(x,y,z)=g(a,b,c)$ with $\gcd(a,b,c)=1$. Removing all multiples of $c$ rules out \emph{every} dilate of this primitive triple at a cost of $1/c$ in density. The role of the additive function $H$ was to restrict the nonconstant triples we had to consider to those for which the possible $c$ have convergent reciprocal sum.

For equal sums of high powers, the largest root takes the place of the middle root. We will see that the possible largest roots of minimal primitive relations already have convergent reciprocal sum, even when we allow the exponent to range over \emph{all} sufficiently large integers. This time we can dispense with the additive function altogether.

\subsection{The construction}
Suppose two different multisets of $\ell$ positive $k$th powers have the same sum. Cancel all common terms, bring the remaining terms to one side, and choose a minimal nonempty vanishing subsum. Divide the roots occurring in this subsum by their greatest common divisor $g$. We obtain a \emph{primitive} relation
\begin{equation}\label{eq:primitive-high}
 \sum_{i=1}^m \sigma_i a_i^k=0,\qquad
 \sigma_i\in\{-1,1\},\quad a_i\in\N,\quad \gcd(a_1,\ldots,a_m)=1.
\end{equation}
By minimality, the relation is also \emph{nondegenerate}, meaning that no nonempty proper subsum vanishes. Since no cancelling pair remains, $3\le m\le2\ell$. Each sign occurs at most $\ell$ times, though the two signs need no longer occur equally often. We impose these restrictions throughout.

Let $M=\max_i a_i$. All terms with base $M$ have the same sign, since an opposite pair would give a vanishing proper subsum. In particular $M\ge2$, and the terms of the opposite sign give
\begin{equation}\label{eq:high-bound}
 M^k\le\ell(M-1)^k,\qquad
 k\le\frac{\log\ell}{-\log(1-1/M)}\le M\log\ell.
\end{equation}
One of the original roots was $gM$. To rule out the equality it therefore suffices to remove all multiples of $M$. We first show how to do this using the following estimate, which we prove in Section~\ref{sec:counting-high}.

\begin{lemma}\label{lem:primitive-count}
For every $\ell\ge2$ and $\varepsilon>0$ there exists $K_0=K_0(\ell,\varepsilon)$ such that, for every $B\ge2$, the number of primitive nondegenerate relations~\eqref{eq:primitive-high} with $M\le B$ and $k\ge K_0$ is $O_{\ell,\varepsilon}(B^\varepsilon)$. We count the exponent $k$, the signs and the ordered tuple of bases as part of the data.
\end{lemma}

If we fix the signs and the exponent $k$ in~\eqref{eq:primitive-high}, we need only count rational points $[a_1:\cdots:a_m]$ on a single diagonal hypersurface. By primitivity, each such point determines the tuple of positive roots and has height $M$. For $m\ge4$, the determinant method estimate of Lutsko, Rome, and Technau~\cite[Corollary~12, (2.3)]{LRT} gives $O_{k,\ell,\varepsilon}(B^\varepsilon)$ nondegenerate solutions with $M\le B$ once $k$ is sufficiently large in terms of $\ell$ and $\varepsilon$. For $m=3$ there are no solutions for $k\ge3$ by Fermat's Last Theorem.

The point of Lemma~\ref{lem:primitive-count} is that it bounds the \emph{total} over infinitely many equations. Even with a uniform estimate for each $k$, summing over the range $K_0\le k\le B\log\ell$ allowed by~\eqref{eq:high-bound} would cost a factor of order $B$. In Section~\ref{sec:counting-high} we avoid this loss by treating the exponent itself as one of the coordinates.

\begin{proof}[Proof of Theorem~\ref{thm:high-powers} assuming Lemma~\ref{lem:primitive-count}]
Take $0<\varepsilon<1$ and $K\ge K_0(\ell,\varepsilon)$. Let $\mathcal M_K$ be the set of maxima $M$ arising in~\eqref{eq:primitive-high} for some $k\ge K$. By~\eqref{eq:high-bound}, each $M$ is at least $U=K/\log\ell$. Taking $K$ large enough that $U\ge2$ and grouping the maxima into dyadic intervals, we obtain
\begin{align*}
 \sum_{M\in\mathcal M_K}\frac1M
 &\le\sum_{j\ge0}
   \frac{|\mathcal M_K\cap[2^jU,2^{j+1}U)|}{2^jU}\\
 &\ll_{\ell,\varepsilon} U^{-1+\varepsilon}\sum_{j\ge0}2^{-j(1-\varepsilon)}
 \ll_{\ell,\varepsilon} K^{-1+\varepsilon}.
\end{align*}
Let $S_K$ consist of the positive integers divisible by no member of $\mathcal M_K$. The reduction above shows that $\{a^k:a\in S_K\}$ is a $B_\ell$-set for every $k\ge K$. Moreover,
\[
 n-|S_K\cap[n]|\le \sum_{M\in\mathcal M_K}\lfloor n/M\rfloor
 \le n\sum_{M\in\mathcal M_K}\frac1M.
\]
Imposing only the exclusions with $M\le T$ gives a periodic set whose proportion in $[n]$ differs from that of $S_K$ by at most $\sum_{M\in\mathcal M_K,\,M>T}1/M$. This tends to zero uniformly in $n$, so $S_K$ has natural density.
\end{proof}

For fixed $K$, deleting the multiples of a single small $M$ could already cost more than we are willing to lose. As for squares, we can instead use valuations to separate two roots of each such relation.

\begin{corollary}\label{cor:high-cover}
For each $\ell\ge2$ there is an integer $K=K(\ell)$ with the following property. For every $\eta>0$ there are finitely many pairwise disjoint sets $S_1,\ldots,S_r\subseteq\N$, each having natural density, such that
\[
 \sum_{i=1}^r d(S_i)\ge 1-\eta.
\]
For every $i$ and every $k\ge K$, the set $\{a^k:a\in S_i\}$ is a $B_\ell$-set.
\end{corollary}

\begin{proof}
Take $K$ large enough for the preceding argument with $\varepsilon=1/2$. Given $\eta>0$, choose $T$ so that $\sum_{M\in\mathcal M_K,\,M>T}1/M<\eta/2$ and delete all multiples of these $M$.

For each $M\in\mathcal M_K$ with $M\le T$, choose a prime $p_M\mid M$. Let $\mathcal P$ be the set of chosen primes. Take $L$ so large that $\sum_{p\in\mathcal P}p^{-L}<\eta/2$ and delete the multiples of $p^L$ for every $p\in\mathcal P$. Color each remaining root $r$ by $(v_p(r))_{p\in\mathcal P}$. Each coordinate is less than $L$, so there are finitely many colors. The valuation conditions are periodic modulo $\prod_{p\in\mathcal P}p^L$, and the same truncation argument gives a natural density for each class. The two deletions cost at most $\eta$ in total.

A nontrivial equality within one class for some $k\ge K$ would yield a relation~\eqref{eq:primitive-high} with $M\le T$, since $gM$ survived. Primitivity gives an $i$ with $p_M\nmid a_i$. Thus
\[
 v_{p_M}(gM)>v_{p_M}(g)=v_{p_M}(ga_i),
\]
contradicting the fact that $gM$ and $ga_i$ have the same color.
\end{proof}

\subsection{Counting the exponent as a coordinate}\label{sec:counting-high}
The key to Lemma~\ref{lem:primitive-count} is to regard $k$ as one more coordinate of the points we are counting. To see why this helps, we allow the exponent to vary over the reals. Somewhat surprisingly, it is the behavior at \emph{irrational} exponents that will control the number of solutions at large integer exponents. For a related application of o-minimal point counting to a fixed irrational exponent, see Harrison~\cite[Theorem~1.3 and \S\S3--4]{Harrison}.

Reorder the terms of~\eqref{eq:primitive-high} so that $a_m=M$ and put $u_i=a_i/M$. For fixed $m$ and signs $\sigma=(\sigma_1,\ldots,\sigma_m)$ let $Z_\sigma$ consist of the points $(t,u_1,\ldots,u_{m-1})$ with $t>0$, $0<u_i\le1$ and, on setting $u_m=1$,
\begin{equation}\label{eq:real-powers}
 \sum_{i=1}^m\sigma_i u_i^t=0,\qquad
 \sum_{i\in I}\sigma_i u_i^t\ne0
 \quad(\varnothing\ne I\subsetneq[m]).
\end{equation}
Since $u^t=\exp(t\log u)$ for $u>0$, this set is definable in the real exponential field $\mathbb R_{\exp}$. Here definable sets are those described by formulas involving the field operations, order, the exponential function and real parameters, with quantifiers over the reals. Projecting such a set amounts to introducing an existential quantifier, so the projection is again definable. By Wilkie's theorem~\cite{Wilkie} this structure is o-minimal. In particular, any definable subset of the real line is a finite union of points and intervals.

For a definable set $Z\subseteq\mathbb R^d$, write $Z^{\rm alg}$ for the union of its connected positive-dimensional semialgebraic subsets. Recall that a semialgebraic set is given by a finite Boolean combination of polynomial equalities and inequalities. For each $\varepsilon>0$, Pila and Wilkie~\cite[Theorem~1.10]{PW} give a \emph{definable} set $W_\varepsilon\subseteq Z^{\rm alg}$ such that
\begin{equation}\label{eq:PW}
 \#\{q\in(Z\setminus W_\varepsilon)\cap\mathbb Q^d:
          \operatorname{ht}(q)\le T\}
 \ll_{Z,\varepsilon} T^\varepsilon\qquad(T\ge1).
\end{equation}
Here $\operatorname{ht}(q)$ is the largest absolute numerator or denominator of the coordinates written in lowest terms. The precise form of~\eqref{eq:PW} matters. Each slice of $Z_\sigma$ at a positive integer $t$ is semialgebraic, so discarding the entire algebraic part could lose every point we wish to count. The definability of $W_\varepsilon$ will allow us to exclude just finitely many exponents.

\begin{lemma}\label{lem:rational-projection}
Every point of $Z_\sigma^{\rm alg}$ has rational first coordinate.
\end{lemma}

\begin{proof}[Proof of Lemma~\ref{lem:primitive-count} assuming Lemma~\ref{lem:rational-projection}]
Apply~\eqref{eq:PW} to the single set $Z_\sigma$, with $t$ among the coordinates being counted. The projection of $W_\varepsilon$ onto the $t$-axis is definable and contained in $\mathbb Q$. It contains no interval of positive length, so it is finite. There are only finitely many choices of $m$ and $\sigma$, so we may choose $K_0$ larger than every exponent in any of these projections.

Each relation counted in Lemma~\ref{lem:primitive-count} now gives a rational point
\[
 (k,a_1/M,\ldots,a_{m-1}/M)\in Z_\sigma\setminus W_\varepsilon.
\]
By~\eqref{eq:high-bound}, its height is at most $B\max(1,\log\ell)$. The least common denominator of the ratios is exactly $M$. Indeed, if $d$ clears all the denominators then $M\mid da_i$ for every $i$, so $M\mid d$ by primitivity. Thus the point recovers the tuple up to the initial reordering. There are at most $m!$ original orderings, and summing~\eqref{eq:PW} over $m$ and $\sigma$ proves the lemma.
\end{proof}

\begin{proof}[Proof of Lemma~\ref{lem:rational-projection}]
Take a point $q$ in a connected positive-dimensional semialgebraic subset $C$ of $Z_\sigma$. Since $q$ is not isolated, analytic curve selection applied to $C\setminus\{q\}$ gives a nonconstant real analytic semialgebraic arc tending to $q$~\cite[\S1.5, Theorem~1.15]{Coste}. Write its coordinates as $t(z),u_1(z),\ldots,u_{m-1}(z)$ and put $u_m(z)=1$. Each coordinate is algebraic over $\mathbb C(z)$ as an analytic germ, since its graph is a one-dimensional semialgebraic set in the plane. We show that $t$ is constant and rational on the arc.

If all the $u_i$ are constant, $t$ must vary. Then the real analytic function $\sum_i\sigma_i u_i^s$ vanishes on an interval and hence for every $s>0$. Letting $s\to\infty$ gives $\sum_{i:u_i=1}\sigma_i=0$. This is impossible, since $u_m=1$ and two terms of opposite signs at $1$ would give a vanishing proper subsum.

Thus some $u_i$ is nonconstant. Suppose that $t$ varies or is constant irrational. Choose an interior parameter $z_0$ outside the finitely many branch values of the algebraic functions such that $t_0=t(z_0)$ is irrational. This is possible since a nonconstant real analytic function takes an interval of values. We will produce a vanishing proper subsum at $z_0$.

To continue the functions $t,u_i$ simultaneously, take the compact connected Riemann surface with function field $\mathbb C(z)(t,u_1,\ldots,u_{m-1})$. The functions $t,u_i$ are single-valued and meromorphic on this surface. Let $P$ be the point above $z_0$ corresponding to our germs. Choosing logarithms real at $P$, the identity
\[
 \sum_i\sigma_i\exp(t\log u_i)=0
\]
holds as an identity of holomorphic germs by~\eqref{eq:real-powers} and the identity theorem.

The logarithms, however, need not return to their initial values upon continuation around a loop. Choose a zero or pole $Q$ of a nonconstant $u_i$, which exists by compactness, and put $v_i=\operatorname{ord}_Q(u_i)$. At least two distinct orders occur, since $v_m=0$. Follow a path from $P$ to a small circle about $Q$, go once positively around it, and return along the reverse path, avoiding all zeros and poles of the $u_i$ and all poles of $t$. The function $t$ returns to its original value, while $\log u_i$ changes by $2\pi\mathrm i v_i$, as one sees by integrating $du_i/u_i$ around the circle.

Continue the identity around this loop $j$ times and evaluate it back at $P$. Grouping terms according to their orders gives
\[
 \sum_{v\in V}\bigl(\ee^{2\pi\mathrm i t_0 v}\bigr)^j A_v=0,\qquad
 A_v=\sum_{i:v_i=v}\sigma_i u_i(P)^{t_0},\qquad
 V=\{v_1,\ldots,v_m\}.
\]
Since $t_0$ is irrational, the numbers $\ee^{2\pi\mathrm i t_0 v}$ are distinct. Taking $0\le j<|V|$ gives an invertible Vandermonde system, so every $A_v$ vanishes. Each is a nonempty proper subsum, contradicting~\eqref{eq:real-powers}. Thus $t$ is constant and rational on the arc, and so also at $q$.
\end{proof}

\subsection{Can we keep all the powers?}\label{sec:high-vojta}
The sets $S_K$ in Theorem~\ref{thm:high-powers} have densities tending to one as $K\to\infty$. Could we take a set of density exactly one for some fixed $K$? Even for one exponent $k$, this would imply that the full set of $k$th powers is a $B_\ell$-set. Indeed, a single nontrivial equality with largest root $M$ gives $\lfloor n/M\rfloor$ dilates in $[n]$ upon scaling all the roots. Each dilate must lose a root. A deleted root belongs to at most $2\ell$ dilates, since specifying which original root it came from determines the dilation factor. We would therefore have to delete at least $\lfloor n/M\rfloor/(2\ell)$ roots from $[n]$.

Raising a positive integer to the $k$th power multiplies its logarithm by $k$ while leaving its prime divisors unchanged. The following consequence of Vojta's inequality shows how the prime divisors of the terms in an additive relation can control their size.

\begin{proposition}\label{prop:radical}
Assume Vojta's truncated height inequality. Let $m\ge3$ and let $y_1,\ldots,y_m$ be nonzero integers with $\gcd(y_1,\ldots,y_m)=1$ and $y_1+\cdots+y_m=0$. If no nonempty proper subsum vanishes, then
\begin{equation}\label{eq:radical}
 \log\max_i |y_i|\ll_m 1+\sum_{p\mid y_1\cdots y_m}\log p.
\end{equation}
\end{proposition}

For $m=3$, Proposition~\ref{prop:radical} is a weak form of
the $abc$ conjecture. More generally, its conclusion is precisely
the first part of the $n$-conjecture of Browkin and
Brzezi\'nski~\cite[\S2, p.~932]{BB}. We include a short
deduction from Vojta's inequality for completeness.

\begin{proof}
We follow the argument of Vojta immediately after
Conjecture~2.7 in~\cite{VojtaABC}.

Let $H$ be the hyperplane $y_1+\cdots+y_m=0$ in the
projective torus
\[
 T=\{[y_1:\cdots:y_m]\in\mathbb P^{m-1}:y_1\cdots y_m\ne0\}.
\]
The key observation is that every irreducible closed
subvariety $Y\subseteq H$ containing a nondegenerate point
has finite stabilizer in $T$. Indeed, otherwise a
one-parameter subgroup of the stabilizer would give an
identity
\[
 y_1t^{e_1}+\cdots+y_mt^{e_m}=0
\]
at such a point, with integers $e_1,\ldots,e_m$ not all
equal. Comparing coefficients gives a vanishing nonempty
proper subsum, a contradiction.

By~\cite[Theorem~5.16(c)]{VojtaTorus}, every such $Y$ is
therefore of logarithmic general type. Consequently, the
same height comparison as in~\cite[following
Conjecture~2.7]{VojtaABC} gives
\[
 \log\max_i|y_i|\ll_Y 1+\sum_{p\mid y_1\cdots y_m}\log p
\]
outside a proper closed subset of $Y$. Indeed, on a log
resolution of the projective closure of $Y$ with reduced
coordinate boundary $D$, the divisor $K_X+D$ is big.
Its height thus controls the projective height outside a
proper closed subset, while Vojta's truncated height
inequality bounds it by twice the truncated counting
function of $D$, up to an additive constant. The latter
is precisely the sum of logarithms above, up to $O_Y(1)$.

Starting with $Y=H$, we repeat the argument on each
irreducible component of the exceptional set containing
a nondegenerate point. Since the dimension strictly
decreases at each step and a zero-dimensional variety
has only finitely many points, the result follows by
induction. Only finitely many varieties arise in this
process, so the final implied constant depends only on $m$.
\end{proof}

We can now immediately complete the proof of Theorem \ref{thm:all-powers}.

\begin{proof}[Proof of Theorem~\ref{thm:all-powers}]
Suppose two distinct multisets of $\ell$ elements of $P_k(n)$ have the same sum. Cancel common terms, take a minimal vanishing subsum and divide the remaining roots by their greatest common divisor. This gives a primitive nondegenerate relation~\eqref{eq:primitive-high} with $3\le m\le2\ell$. Applying Proposition~\ref{prop:radical} to $y_i=\sigma_i a_i^k$ gives
\[
 k\log M\ll_m 1+\sum_{p\mid a_1\cdots a_m}\log p
 \le 1+\sum_{i=1}^m\log a_i\le 1+m\log M.
\]
Since $M\ge2$, dividing by $\log M$ gives $k\ll_m 1$. As $m\le2\ell$, this bounds $k$ in terms of $\ell$ alone.
\end{proof}

How large must $k$ be? The argument gives no explicit threshold. The Lander--Parkin--Selfridge conjecture~\cite[p.~458, question~(c)]{LPS} would give the explicit threshold $k\ge2\ell+1$, since it predicts that a nontrivial equality of sums of positive $k$th powers must involve at least $k$ terms after cancellation. For $\ell=2$ this predicts that the fifth powers already form a Sidon set (see also~\cite[\S6.1]{CMY}). This would be sharp for $\ell=2$, since
\[
 59^4+158^4=133^4+134^4.
\]

\section{Concluding remarks}\label{sec:concluding}

For fixed $k$ and sufficiently large $\ell$, even requiring that~\eqref{eq:general-mean} have only diagonal solutions forces $|A|=o(n)$. For fixed $\ell$ and sufficiently large $k$, Theorem~\ref{thm:high-powers} gives $B_\ell$-sets in $P_k(n)$ of relative density tending to one as $k\to\infty$.

In contrast, requiring \emph{every} $k$-term sum to determine its summands up to permutation forces $|A|=o(n)$ by Theorem~\ref{thm:B_k-sets-of-kth-powers}. In light of the Sidon bound in Remark~\ref{rem:sidon}, we would also like to conjecture the following possible strengthening.

\begin{conjecture}\label{conj:power-saving}
For every fixed $k\ge2$ there exists a constant $c=c(k)>0$ such that every $B_k$-set $A\subseteq P_k(n)$ satisfies
\[
 |A|\ll_k n^{1-c}.
\]
\end{conjecture}

For $k \geq 3$, both Conjecture \ref{conj:mean} and Conjecture \ref{conj:power-saving} seem currently out of reach of GPT Astra 6.3 capabilities. 

\bigskip

\begin{samepage}
\noindent\textbf{Acknowledgments and AI declaration.} The final proofs of Theorems~\ref{thm:B_k-sets-of-kth-powers}, ~\ref{thm:3-ap-squares-almost-not-partition-regular}, 1.5 and 1.6 are all due to ChatGPT-6.2 and were discovered through repeated interactions. The underlying intuition and overall direction of the work are due to the authors, who are also entirely responsible for its content.

We would also like to thank Ernie Croot, Vesselin Dimitrov and Sarah Peluse for useful discussions. 
\end{samepage}

\end{document}